\documentclass[12pt,reqno]{amsart}
\usepackage[T1]{fontenc}
\usepackage{amsmath,amssymb,amsthm}
\usepackage[margin=1.04in]{geometry}
\usepackage{xcolor}
\usepackage{graphicx}
\usepackage{etoolbox}
\usepackage{hyperref}
\hypersetup{colorlinks=true,citecolor=red,linkcolor=blue}
\renewcommand{\eqref}[1]{\hyperref[#1]{\textcolor{blue}{\textup{(\ref*{#1})}}}}
\numberwithin{equation}{section}
\makeatletter
\patchcmd{\@setaddresses}{\/:\space}{\/.\space}{}{}
\patchcmd{\@setaddresses}{\/:\space}{\/.\space}{}{}
\makeatother

\newtheorem{theorem}{Theorem}[section]
\newtheorem{lemma}[theorem]{Lemma}
\newtheorem{corollary}[theorem]{Corollary}
\newtheorem{proposition}[theorem]{Proposition}
\theoremstyle{remark}
\newtheorem*{remark}{Remark}
\theoremstyle{plain}
\newcommand{\E}{\mathcal E}
\newcommand{\HS}{\mathrm{HS}}
\newcommand{\R}{\mathbb R}
\newcommand{\Z}{\mathbb Z}
\newcommand{\T}{\mathbb T}
\newcommand{\C}{\mathbb C}
\newcommand{\one}{\mathbf 1}
\newcommand{\calH}{\mathcal H}
\newcommand{\calM}{\mathcal M}
\newcommand{\calJ}{\mathcal J}
\DeclareMathOperator{\ran}{ran}
\DeclareMathOperator{\Tr}{Tr}

\DeclareMathOperator{\supp}{supp}
\DeclareMathOperator{\intt}{int}
\newcommand{\ms}{\par\medskip}
\title[Riesz bases on convex bodies and cylinders]{Exponential Riesz bases on convex bodies and cylinders}
\author{Ming-liang Chen}
\address{Key Laboratory of Computing and
Stochastic Mathematics (Ministry of Education), School of Mathematics
and Statistics, Hunan Normal University, Changsha, Hunan 410081, P.R. China.}
\email{mathcml@163.com}
\author{Jia Zheng$^*$}
\address{School of Mathematical Science, Jiangxi Science and Technology Normal University, Nanchang, Jiangxi 330038, P.R. China}
\email{zhengjiamath@163.com}
\date{December 13, 2026}
\makeatletter
\@ifundefined{subjclassname@2020}{%
  \@namedef{subjclassname@2020}{\textup{2020} Mathematics Subject Classification}%
}{}
\makeatother
\begin{document}
\thanks{$^*$Corresponding author.}

\let\plaincite\cite
\renewcommand{\cite}[1]{\textcolor{red}{\plaincite{#1}}}

\begin{abstract}
Let $K$ be a convex body. We prove that if $L^2(K)$ admits a Riesz
basis of exponentials, then $K$ is a centrally symmetric polytope
and all its facets are centrally symmetric.
This extends three classical necessary conditions for an orthogonal
basis of exponentials to Riesz bases. In dimensions two and
three the converse also holds. R. Greenfeld and N. Lev
(Spectrality and tiling by cylindric domains, \emph{J. Funct.
Anal.} \textbf{271} (2016), 2808--2821) proved that a cylinder
is spectral if and only if its base is spectral.
We prove the corresponding assertion for exponential Riesz bases
when the base is a convex body of dimension at most three.
For a bounded measurable base we obtain a necessary condition
on its essential boundary. In $\mathbb{R}$, we prove the assertion for
bounded unions of intervals whose endpoints have at most two
accumulation points.
\end{abstract}
\maketitle

\section{Introduction}

\subsection{Spectral and Riesz bases on convex bodies}
In classical Fourier analysis, we know that $L^2([0,1]^n)$
admits the orthonormal basis
$\{e^{2\pi i\langle k,x\rangle}\}_{k\in\Z^n}$. How much does this depend
on the shape of the cube? More precisely, let $\Omega\subset\R^n$ be
a bounded measurable set of positive measure. When can we choose
a countable set $\Lambda\subset\R^n$ so that the exponential system
\[
 \E(\Lambda)=\{e_\lambda\}_{\lambda\in\Lambda},\qquad
 e_\lambda(x)=e^{2\pi i\langle\lambda,x\rangle},
\]
forms a basis in $L^2(\Omega)$?

\begin{figure}[htbp]
\centering
\includegraphics[trim=1.2pt 1.2pt 1.2pt 1.2pt,width=322.37474pt,height=117.23795pt]{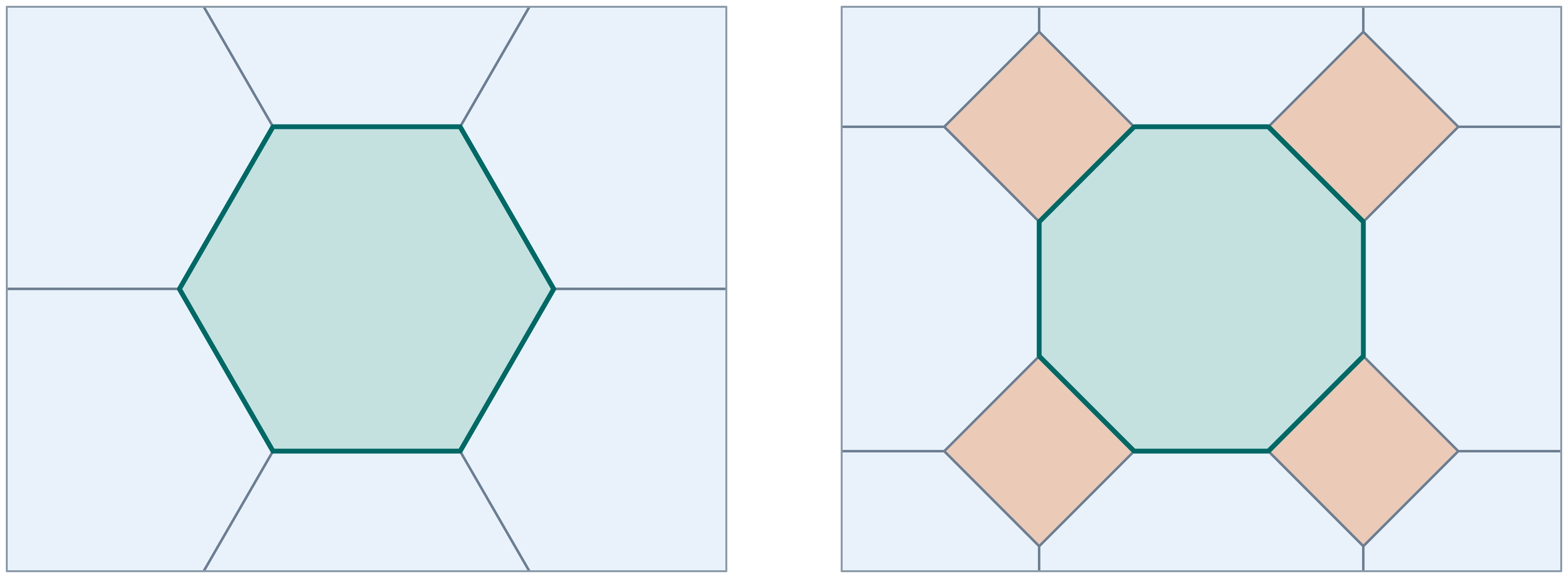}
\caption{The hexagons tile the plane. The octagons in the
arrangement on the right leave square gaps.}\label{hexoct}
\end{figure}

\ms
The answer depends on what we require of the ``basis''. Ideally,
we would like $\E(\Lambda)$ to be an \emph{orthogonal basis}
in $L^2(\Omega)$, as in the case of the unit cube. We then
call $\Lambda$ a \emph{spectrum} of $\Omega$ and say that
$\Omega$ is \emph{spectral}. The problem of characterizing spectral sets
has attracted much attention since Fuglede~\cite{Fug}
conjectured in 1974 that $\Omega$ is spectral if and only if
it tiles $\R^n$ by translations (that is, for some countable
set $T\subset\R^n$, almost every point of $\R^n$ belongs to
exactly one of the sets $\Omega+t$, $t\in T$).
Both implications fail in every dimension $n\ge2$
(see \cite{Tao,Mat,KMS,KMT,FR,FMM,Zhang}). Recently,
Lev and Matolcsi~\cite{LM}
proved that the conjecture holds in every dimension
if $\Omega$ is a convex body, that is, a compact convex set
with nonempty interior. The only convex bodies which tile the
plane by translations are parallelograms and centrally symmetric
hexagons. Iosevich, Katz and Tao~\cite{IKT} had already shown
that these are precisely the spectral convex bodies in the plane.
Thus, of the two regular polygons in Figure~\ref{hexoct}, only
the hexagon has a spectrum.

\ms
On the octagon, one may still hope to choose $\Lambda$ so that
every square integrable function has a unique and stable
expansion $f=\sum_{\lambda\in\Lambda}c_\lambda e_\lambda$.
If we apply a bounded invertible linear operator to an
orthonormal basis in $L^2(\Omega)$, we preserve both uniqueness
and stability of the expansion. A basis obtained in this way
is called a \emph{Riesz basis}. When $\E(\Lambda)$ is a Riesz
basis, $\Lambda$ serves both for sampling and for interpolation
(see Debernardi and Lev~\cite{DL}). On the line, Seip~\cite{Seip}
proved the existence of a Riesz basis for the union of two
bounded intervals. Kozma and Nitzan~\cite{KN} extended this
result to every finite union of bounded intervals. The
corresponding problem for arbitrary bounded measurable sets
of positive measure remained open until Kozma, Nitzan and
Olevskii~\cite{KNO} constructed a set on the line with no
Riesz basis of exponentials.

\ms
In the plane, Lyubarskii and Rashkovskii~\cite{LR} constructed
Riesz bases of exponentials for centrally symmetric convex
polygons with vertices in a lattice. Debernardi and
Lev~\cite{DL} removed the lattice assumption and
proved that a convex polytope in $\R^n$ admits a Riesz basis
of exponentials if the polytope and all its faces are centrally
symmetric.
Thus we can approximate a disk as closely as we wish by
inscribed regular polygons with an even number of sides, each
of which admits a Riesz basis. Yet the question for the disk
itself remained open until recently, when Wan~\cite{Wan} and
Ortega-Cerd\`a~\cite{OC} proved that neither a disk nor a
triangle admits a Riesz basis.

\ms
The regular octagon in Figure~\ref{hexoct} therefore admits
a Riesz basis although it does not tile the plane by translations.
Must a convex body admitting a Riesz basis nevertheless be a
centrally symmetric polytope with centrally symmetric facets?
We answer this question in the affirmative in our main theorem.

\begin{theorem}\label{main}
Let $K$ be a convex body in $\R^n$, $n\ge2$. Suppose that $L^2(K)$
admits a Riesz basis of exponentials. Then $K$ is a centrally symmetric
polytope and every facet of $K$ is centrally symmetric.
\end{theorem}

\noindent\textbf{Main contributions of Theorem~\ref{main}.}\nopagebreak
\begin{enumerate}
\item Lev and Matolcsi~\cite{LM} proved that every spectral
convex body is a polytope. We prove that $K$ must still be
a polytope under the weaker assumption that $L^2(K)$ admits
a Riesz basis of exponentials.

\item Kolountzakis~\cite{Kol00} proved that every spectral convex
body is centrally symmetric. We obtain the same conclusion for
Riesz bases. Using the projections of Section~\ref{one}, we
show in Section~\ref{two} that each facet of $K$ has an opposite
facet of the same area.

\item Greenfeld and Lev~\cite{GL17} proved that every facet of
a spectral convex polytope is centrally symmetric. We extend
this result to Riesz bases by comparing opposite faces within
a single facet. The key step is to isolate the contribution
of this facet when the projections on several facets change
simultaneously.
\end{enumerate}

In dimensions two and three all remaining faces are segments or
points. Hence the converse to Theorem~\ref{main} follows from
the result of Debernardi and Lev~\cite{DL}. For example, a
regular $m$-gon admits an orthogonal basis of exponentials
precisely when $m=4$ or $m=6$. It admits a Riesz basis of
exponentials precisely when $m$ is even.

\subsection{Riesz bases on cylinders}
The two symmetry conditions in Theorem~\ref{main} also arise in
the study of spectral products.
Greenfeld and Lev~\cite{GL20} proved that if $A$ is a convex
polytope, $B$ is a bounded measurable set and $A\times B$ is
spectral, then $A$ and its facets are centrally symmetric.
Does spectrality itself pass to the factors? Somlai~\cite{Somlai}
constructed two bounded sets whose product is spectral although
one of the factors has no spectrum.

\ms
When one factor is an interval, however, the answer is affirmative.
Let $I$ be a bounded interval of positive length and let
$B\subset\R^d$ be bounded and measurable with $|B|>0$.
Greenfeld and Lev~\cite{GL} proved that $I\times B$ is spectral
if and only if $B$ is spectral. Kolountzakis, C.-K. Lai, K. Lai
and Li~\cite{KLLL} extended this result to the product of
normalized Lebesgue measure on $I$ and a compactly supported
Borel probability measure. For Riesz bases, one implication
is immediate. If $(e_\beta)_{\beta\in\Gamma}$ is a Riesz basis
in $L^2(B)$, then
\[
 \{e^{2\pi i kt/|I|}\,e_\beta(x)\}_{k\in\Z, \beta\in\Gamma}
\]
is a Riesz basis in $L^2(I\times B)$.

\ms
Does the converse hold? A basis on $I\times B$ need not have
this product form. In the orthogonal case, Greenfeld and
Lev~\cite{GL} used the following observation. Write
$\widehat g(\lambda)=\int g(x)\overline{e_\lambda(x)}\,dx$
for the Fourier transform of an integrable function $g$.
For any two distinct points $(\alpha,\beta),(\alpha',\beta')$
of a spectrum of $I\times B$, orthogonality implies
\[
 \widehat{\one_I}(\alpha-\alpha')\,
 \widehat{\one_B}(\beta-\beta')=0 .
\]
If $|\alpha-\alpha'|<1/|I|$, the first factor cannot vanish.
Thus the second coordinates in a half-open strip of width
$1/|I|$ form an orthogonal set on $B$. For a Riesz basis both
factors may be nonzero. When $B$ is a convex body we can
apply Theorem~\ref{main} to $\overline I\times B$. Each facet
$F$ of $B$ corresponds to a facet $\overline I\times F$ of
the cylinder, so both symmetry conditions pass to $B$.

\begin{theorem}\label{factor}
Let $B\subset\R^d$ be a convex body and suppose that $L^2(I\times B)$ admits an
exponential Riesz basis. Then $B$ is a centrally symmetric polytope
with centrally symmetric facets. In particular, $L^2(B)$ admits an
exponential Riesz basis in each of the following cases.
\begin{enumerate}
\item $d\le3$.
\item An invertible affine map takes all the vertices of $B$ into $\mathbb Q^d$.
\end{enumerate}
\end{theorem}

For a bounded measurable set $B\subset\R^d$ of positive measure,
we denote by $Z_B$ the \emph{essential boundary} of $B$, that
is, the set of points $x\in\R^d$ for which both $B$ and its
complement have positive measure in every neighborhood of $x$.
In Section~\ref{line}, we prove that if $L^2(I\times B)$ admits
a Riesz basis of exponentials, then
\[
 C_0^{-1}|Z_B\setminus B|\le |Z_B\cap B|
 \le C_0|Z_B\setminus B|
\]
for some constant $C_0>0$.

\ms
When $Z_B$ is countable, both sides of this estimate vanish.
On the line we can go further. Suppose that $B$ is a bounded
union of intervals whose endpoints have at most two accumulation
points. We prove that if $L^2(I\times B)$ admits a Riesz basis
of exponentials, then so does $L^2(B)$. The same conclusion holds
whenever the set of accumulation points is contained in
$x_0+h\Z$ for some $x_0\in\R$ and $h>0$. For a general measurable
set on the line the question remains open (see Section~\ref{open}).

\ms
\noindent\textbf{Methodology.} We used OpenAI's GPT-pro to help
develop two parts of the proof of Theorem~\ref{main}.
The first difficulty arose in proving that $K$ is a polytope.
A ray from a boundary point may have only its initial point
in common with $K$ although arbitrarily close rays enter $K$.
How can a projection estimate valid almost everywhere detect
a single missing direction? The entire ray may lie in the
exceptional set. Our discussions with GPT led us to vary
the direction of the ray and the step length independently.
The idea was to compare the two orders in which we let the
step length tend to zero and the direction approach the
missing direction. We could then use the estimate along
nearby rays.

\ms
To prove the central symmetry of a facet, we needed to
compare the areas of two opposite faces within that facet.
The four projections involved in the comparison could all
have infinite trace. Our work with GPT led us to take
differences of projections before computing their traces.
We still had to separate the contribution of the chosen
facet from simultaneous changes on other facets. With GPT's
help we developed the Gram matrix argument in
Proposition~\ref{transverse} to obtain an estimate valid
for any finite family of vectors, with a bound independent
of their number. We also used GPT to check the finite-dimensional
compression and the fourth moment example, edit the English
text and prepare the figures in TikZ.

\section{Preliminaries}\label{one}

By Wan~\cite{Wan}, every edge of a convex polygon admitting
a Riesz basis has a parallel edge. This condition alone does
not imply that the two edges have the same length. To compare
their lengths, or the areas of opposite facets in higher
dimensions, we shall express these quantities as traces of
projections.

\subsection{Riesz bases and projections}\label{gapsection}
Let $K\subset\R^n$ be a bounded measurable set of positive
measure and let $\Lambda\subset\R^n$ be countable. By
Christensen~\cite{Christensen}, $\E(\Lambda)$ is a Riesz basis
in $L^2(K)$ if and only if it is complete and there are constants
$0<a\le b<\infty$ for which
\begin{equation}\label{synth}
 a\sum_{\lambda\in\Lambda}|c_\lambda|^2
 \le \Big\|\sum_{\lambda\in\Lambda}c_\lambda e_\lambda\Big\|_{L^2(K)}^2
 \le b\sum_{\lambda\in\Lambda}|c_\lambda|^2
\end{equation}
for every finitely supported family $(c_\lambda)_{\lambda\in\Lambda}$.
Equivalently, the synthesis operator
$Tc=\sum_{\lambda\in\Lambda}c_\lambda e_\lambda$ is a bounded
isomorphism from $\ell^2(\Lambda)$ onto $L^2(K)$.

\ms
Suppose that $\E(\Lambda)$ is a Riesz basis. We first reduce
to integer indices. By Debernardi and Lev~\cite{DL}, $\Lambda$
is separated, that is, $|\lambda-\lambda'|\ge\delta>0$ for
distinct $\lambda,\lambda'\in\Lambda$. By stability we can
choose $0<\eta<\delta/2$ so that moving each $\lambda$ by
less than $\eta$ preserves the basis property. After choosing
the coordinate axes, we round each $\lambda$ to a nearest point $\lambda'$
of $N^{-1}\Z^n$. For all sufficiently large integers $N$,
\[
 |\lambda'-\lambda|\le\frac{\sqrt n}{2N}<\eta,\qquad
 \overline{K/N}\subset(-1/2,1/2)^n .
\]
Since $e_{N\lambda'}(x/N)=e_{\lambda'}(x)$, the indices
$N\lambda'$ yield a Riesz basis on $K/N$. We keep the
notation $K,\Lambda$ for the rescaled set and the new indices.

\ms
We use Haar measure of mass one on $\T^n=\R^n/\Z^n$.
Let $\delta_k$ be the $k$th unit vector of $\ell^2(\Z^n)$
and let $\mathcal F c=\sum_k c_k e_k$ for $c\in\ell^2(\Z^n)$.
We shall use two orthogonal projections on $\ell^2(\Z^n)$.
The first retains the coefficients in $\Lambda$ and the
second sets the Fourier series equal to zero off $K$. Thus
\[
 (Q_\Lambda c)_k=\one_\Lambda(k)c_k,\qquad
 \mathcal F(P_Kc)=\one_K\mathcal F c .
\]
For $c\in\ran Q_\Lambda$, we have
$\mathcal F(P_Kc)=\one_K\sum_{\lambda\in\Lambda}c_\lambda e_\lambda$.
Extending functions in $L^2(K)$ by zero, we can therefore
identify the synthesis operator with
$P_K\colon\ran Q_\Lambda\to\ran P_K$.
By the projection criterion used by Ortega-Cerd\`a~\cite{OC}
and Lee~\cite{Lee}, this operator is invertible if and only if
\begin{equation}\label{gap}
                  \|P_K-Q_\Lambda\|=\rho<1 .
\end{equation}
For completeness, suppose first that $P_K|_{\ran Q_\Lambda}$
is invertible. This map and its adjoint $Q_\Lambda|_{\ran P_K}$
are both bounded below by some $\gamma\in(0,1]$. Writing $A=P_K$
and $Q=Q_\Lambda$, we get
\[
 \max\{\|(1-A)Q\|,\|(1-Q)A\|\}\le\sqrt{1-\gamma^2}.
\]
Since $(A-Q)v=A(1-Q)v-(1-A)Qv$ is an orthogonal decomposition
and $\|A(1-Q)\|=\|(1-Q)A\|$, it follows that
$\|(A-Q)v\|^2\le(1-\gamma^2)(\|(1-Q)v\|^2+\|Qv\|^2)$.
This proves \eqref{gap}.

\ms
Conversely, for any orthogonal projections $A,Q$ with
$\|A-Q\|\le\rho<1$
and any $f\in\ran A$, we have $f-Qf=(A-Q)f$. By orthogonality,
\[
 \|Qf\|^2=\|f\|^2-\|(A-Q)f\|^2\ge(1-\rho^2)\|f\|^2 .
\]
Interchanging $A$ and $Q$ yields the same bound for $A|_{\ran Q}$.
The two restrictions are adjoints of each other. Since both
are bounded below, their ranges are closed and dense in
$\ran Q$ and $\ran A$, respectively. Moreover,
$AQA\ge(1-\rho^2)A$, so $AQA+1-A$ is invertible.
For $g=Qf$ with $f\in\ran A$, we have $Ag=AQAf$, whence
\begin{equation}\label{pinv}
 (Q|_{\ran A})^{-1}g=(AQA+1-A)^{-1}Ag\qquad(g\in\ran Q).
\end{equation}

\begin{figure}[!htb]
\centering
\includegraphics[trim=1.2pt 1.2pt 1.2pt 1.2pt,width=439.2686pt,height=98.41328pt]{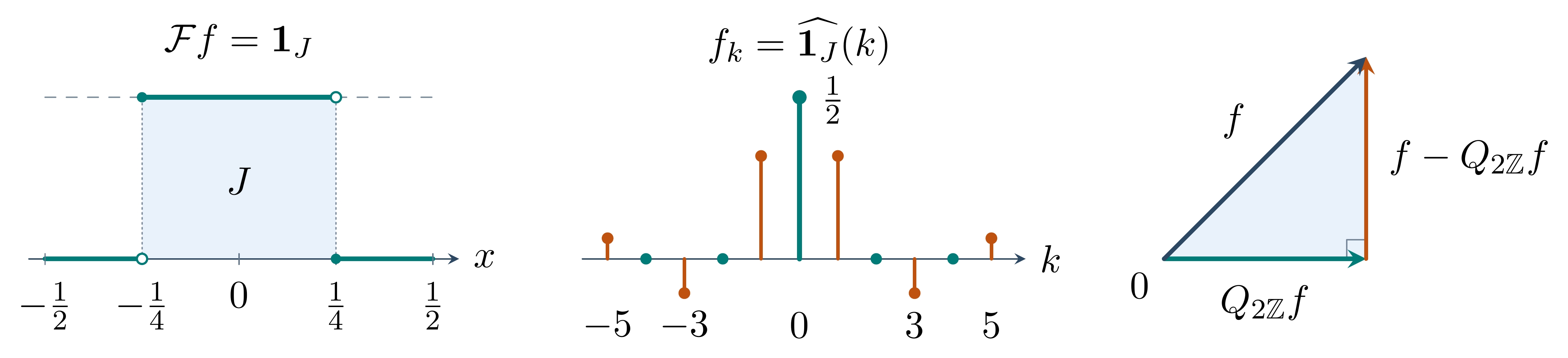}
\caption{For $f=P_J\delta_0$, the middle panel shows the even
coefficients in green and the odd ones in orange. The two
orthogonal components on the right both have norm $1/2$.}
\label{twoprojections}
\end{figure}

\ms
Consider the interval $J=[-1/4,1/4)$ with spectrum $2\Z$.
For $f=P_J\delta_0$ (Figure~\ref{twoprojections}), we have
\[
 f_0=\tfrac12,\qquad
 f_k=\int_J e^{-2\pi ikx}\,dx
     =\frac{\sin(\pi k/2)}{\pi k}\quad(k\ne0).
\]
Since $Q_{2\Z}f=\tfrac12\delta_0$ and $\|f\|^2=|J|=1/2$, we obtain
\[
 \|(P_J-Q_{2\Z})f\|^2
  =\|f\|^2-\|Q_{2\Z}f\|^2=\tfrac12\|f\|^2 .
\]
It follows that $\|P_J-Q_{2\Z}\|\ge 1/\sqrt2$.

\subsection{Sections of a set}\label{sections}
\begin{figure}[!htbp]
\centering
\includegraphics[trim=1.2pt 1.2pt 1.2pt 1.2pt,width=397.75163pt,height=91.1966pt]{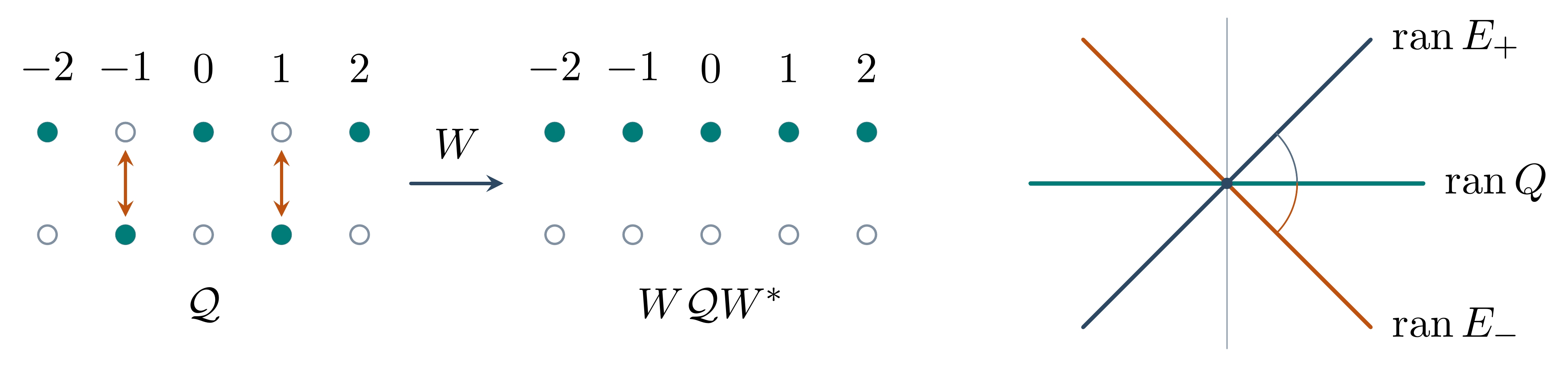}
\caption{The filled dots mark the entries retained before
and after applying $W$. In the real plane on the right,
both possible ranges of $A(t)$ make an angle of $45^\circ$
with the fixed line $\ran Q$.}
\label{tworows}
\end{figure}

To prove the reverse inequality for $J$, we consider the
even and odd integers together. On two copies of $\ell^2(\Z)$, let
\[
 \mathcal P=P_J\oplus P_J,\qquad
 \mathcal Q=Q_{2\Z}\oplus Q_{2\Z+1}.
\]
The two blocks of $\mathcal P-\mathcal Q$ have the same
norm since $P_J$ commutes with the shift. The projection
$\mathcal Q$ keeps the first entry in even columns and the
second in odd columns. To make the choice independent of the
column, we interchange the entries in the odd columns
(Figure~\ref{tworows}). For $c=(c_l)\in\ell^2(\Z,\C^2)$,
let $(Wc)_l=U^{-l}c_l$, where
$U=\bigl(\begin{smallmatrix}0&1\\1&0\end{smallmatrix}\bigr)$.
Then
\[
 (W\mathcal Q W^*c)_l=Qc_l,\qquad
 Q=\begin{pmatrix}1&0\\0&0\end{pmatrix}.
\]
To compute $W\mathcal P W^*$, let
$E_\pm=\tfrac12\bigl(\begin{smallmatrix}1&\pm1\\\pm1&1\end{smallmatrix}\bigr)$
be the projections onto the lines spanned by $(1,\pm1)$.
Since $U^{-l}=E_++(-1)^lE_-$ and $(-1)^l=e_l(-1/2)$,
\[
 \mathcal F(Wc)(t)=E_+\mathcal F c(t)+E_-\mathcal F c(t-1/2).
\]
Thus on $\ran E_-$ we translate by half a period before
multiplying by $\one_J$ and then translate back. On $\ran E_+$
we simply multiply by $\one_J$. Since $J$ and $J+1/2$ partition
$\T$, the multiplier for $W\mathcal P W^*$ is
\[
 A(t)=\one_J(t)E_++\one_J(t-1/2)E_-
 =\begin{cases}
    E_+ & (t\in J),\\
    E_- & (t\notin J).
   \end{cases}
\]
In both cases $(A(t)-Q)^2=\tfrac12 I$. Since $W$ and
$\mathcal F$ are unitary, we obtain
\[
 \|P_J-Q_{2\Z}\|=\|\mathcal P-\mathcal Q\|
 =\sup_{t\in\T}\|A(t)-Q\|=1/\sqrt2 .
\]

\ms
We now return to $K$ and $\Lambda$ in \eqref{gap}. Our aim
is to keep $Q$ fixed as the section of $K$ varies. Write
$n=r+m$ with $r,m\ge0$.
For a fixed Borel representative of $K$ and $z\in\T^r$,
let $K_z=\{u\in\T^m:(z,u)\in K\}$. In place of the two rows
in Figure~\ref{tworows} we use the closure $X$ of the translates
of $\one_\Lambda$ in $\{0,1\}^{\Z^n}$ for pointwise convergence.
For $a,l\in\Z^r$ and $b,k\in\Z^m$, we write
\[
 (\tau_{a,b}\omega)(l,k)=\omega(l+a,k+b).
\]
Since $\Z^n$ is amenable and $X$ is compact and metrizable,
we may choose an ergodic shift-invariant Borel measure $\mu$
of mass one on $X$ (see Bj\"orklund and Fish~\cite{BF}).
Only the constants in $\mathcal K=L^2(X,\mu)$ are fixed by
all shifts. As in the example, column zero determines which
entries to keep. Thus on $\calH=\mathcal K\otimes\ell^2(\Z^m)$
we let $(Qf)(\omega,k)=\omega(0,k)f(\omega,k)$.
Let $E$ be the joint spectral measure of the shifts
$U_a f=f\circ\tau_{a,0}$ on $\mathcal K$, so that
$U_a=\int_{\T^r}e_a(\theta)\,dE(\theta)$. For $2\Z$ the shift
$U_1$ interchanges the two rows, so $E(\{0\})=E_+$ and
$E(\{1/2\})=E_-$. In general we replace the sum over these
two points by a spectral integral and restrict the Fourier
series in the remaining coordinates to $K_{t-\theta}$.

\begin{lemma}\label{sectionestimate}
For almost every $t\in\T^r$ we have
\begin{equation}\label{fiber}
 \|A(t)-Q\|\le\rho,\qquad
 A(t)=\int_{\T^r}dE(\theta)\otimes P_{K_{t-\theta}} .
\end{equation}
For $m=0$ the second factor is $\one_K(t-\theta)$.
\end{lemma}

\begin{proof}
For $\omega\in X$, let $Q_\omega$ multiply by $\omega$ on
$\ell^2(\Z^n)$. Since $(P_K\delta_k)_j=\widehat{\one_K}(j-k)$,
$P_K$ commutes with lattice translations. Hence \eqref{gap}
holds for every translate of $\Lambda$. Pointwise convergence
of the indicators implies strong convergence of the coordinate
projections, so $\|P_K-Q_\omega\|\le\rho$ for all $\omega\in X$.
On $L^2(X,\mu;\ell^2(\Z^n))$, let $\mathcal P$ and $\mathcal Q$
act on the fiber at $\omega$ as $P_K$ and $Q_\omega$, respectively.
Thus $\|\mathcal P-\mathcal Q\|\le\rho$. To make the choice
of entries independent of $l$, we translate the rows in column
$l$ by $-l$. Since $\mu$ is shift-invariant, the operator
$(Wf)(\omega,l,k)=f(\tau_{-l,0}\omega,l,k)$ is unitary.
For the shift $(S_af)(\omega,l,k)=f(\omega,l-a,k)$, we obtain
\begin{align*}
 (W\mathcal Q W^*f)(\omega,l,k)
   &=(\tau_{-l,0}\omega)(l,k)f(\omega,l,k)
     =\omega(0,k)f(\omega,l,k),\\
 (WS_aW^*f)(\omega,l,k)
   &=f(\tau_{-a,0}\omega,l-a,k)=(U_{-a}S_af)(\omega,l,k).
\end{align*}
Under Fourier series in $l$, the first operator acts by $Q$
for every $t$ and the second by
$e_a(t)U_{-a}=\int e_a(t-\theta)\,dE(\theta)$.
The shifts in $k$ are unchanged. By the joint spectral theorem,
the symbol of the transformed $\mathcal P$ is therefore
$\one_K(t-\theta,u)$, where $u$ is the Fourier variable of $k$.
Writing $\mathcal F_l$ for Fourier series in $l$, we obtain
\[
 \mathcal F_l W(\mathcal P-\mathcal Q)W^*\mathcal F_l^{-1}
     =\int_{\T^r}^{\oplus}(A(t)-Q)\,dt .
\]
Since $\calH$ is separable, the essential supremum of
$\|A(t)-Q\|$ equals $\|\mathcal P-\mathcal Q\|\le\rho$.
A change of representative leaves $\mathcal P$ unchanged and
hence also $A(t)$ for almost every $t$, though possibly not at
a prescribed $t$ since $E$ can have atoms.
\end{proof}

\ms
We record how null sets enter the strong limits below.
After Fourier transformation in the last $m$ coordinates the
joint spectral measure is the product of $E$ and the
multiplication spectral measure on $\T^m$. Let $(w_j)_{j\ge1}$
be dense in the unit sphere of $\mathcal K$ and put
$\lambda_E(H)=\sum_{j\ge1}2^{-j}\langle E(H)w_j,w_j\rangle$.
Then $\lambda_E(H)=0$ exactly when $E(H)=0$. By Fubini's
theorem, a Borel set whose $u$-section is null for every
$\theta$ is null for $\lambda_E\otimes du$ and hence for the
joint spectral measure, as can be checked on elementary tensors.
Thus uniformly bounded symbols that converge for every $\theta$
and almost every $u$ give strongly convergent operators, even
when $E$ has atoms.

\subsection{The trace}\label{tracesection}
\begin{figure}[!htb]
\centering
\includegraphics[trim=1.2pt 1.2pt 1.2pt 1.2pt,width=413.33902pt,height=147.19075pt]{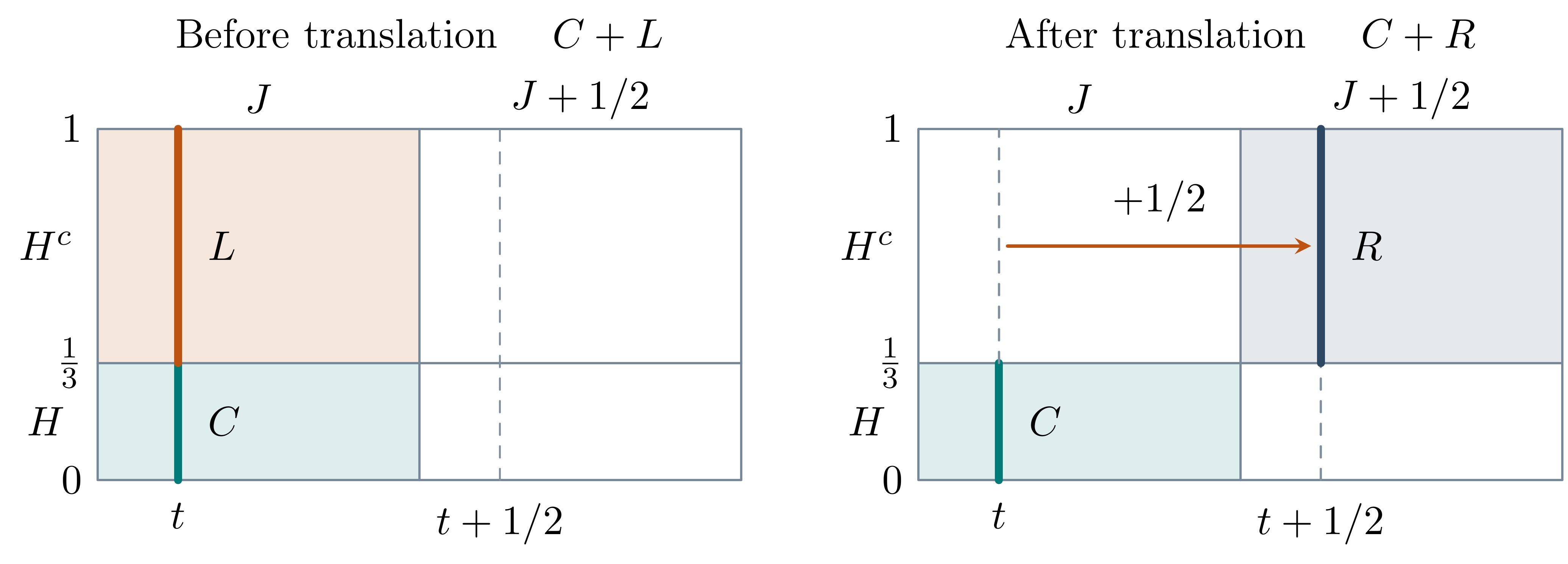}
\caption{The solid segments have lengths $\tau(C)$, $\tau(L)$ and $\tau(R)$.}
\label{translatedsections}
\end{figure}

We pass from $J$ to $J\times\T$ with spectrum
$\Lambda=2\Z\times\Z$. Let $H=[0,1/3)$ and $H^c=\T\setminus H$.
Translating $J\times H^c$ by $(1/2,0)$ leaves each $e_\lambda$,
$\lambda\in\Lambda$, unchanged. Thus $\Lambda$ is also a spectrum of
\[
 K=(J\times H)\cup\big((J+1/2)\times H^c\big).
\]
The two rows in Figure~\ref{tworows} now repeat at each $k\in\Z$.
For $t\in J$, the term with $E_+$ in \eqref{fiber} comes from
the section at $t$ and the term with $E_-$ from the section
at $t+1/2=t-1/2$ in $\T$. We write $C$ for the projection
corresponding to the fixed lower segment $H$. For the upper
segment $H^c$, we write $L$ before the translation and $R$
afterwards. Thus
\[
 C=E_+\otimes P_H,\qquad L=E_+\otimes P_{H^c},\qquad
 R=E_-\otimes P_{H^c}.
\]
In Figure~\ref{translatedsections} the projection changes from
$C+L=E_+\otimes 1$ to $C+R=A(t)$ while $Q$ stays fixed.
All three projections $C,L,R$ have infinite rank. To recover
the length of $H$, we compute a diagonal block of $C$.
For every $k\in\Z$,
\[
 C_{kk}=\langle P_H\delta_k,\delta_k\rangle E_+
 =\Big(\int_H |e_k(u)|^2\,du\Big)E_+
 =\frac16\begin{pmatrix}1&1\\1&1\end{pmatrix}.
\]
Each diagonal block has trace $|H|$. To count this length only
once, we take $\tau(T)=\Tr(T_{00})$ in this example. Since
$E_+$ and $E_-$ have rank one, we obtain
\[
 \tau(C)=|H|=\tfrac13,\qquad \tau(L)=\tau(R)=|H^c|=\tfrac23 .
\]

\ms
We now consider operators whose diagonal blocks are related
by shifts.
Let $\mathcal D$ be the algebra of multiplication operators
on $\mathcal K$ commuting with all $U_a$ and let $\mathcal D'$
be its commutant. For $b\in\Z^m$, let $D_b f=f\circ\tau_{0,b}$.
We write $T_{ij}$ for the block of $T$ from site $j$ to site
$i$ and use the von Neumann algebra $\calM$ of operators on
$\calH$ satisfying
\[
 T_{ij}\in\mathcal D',\qquad T_{i+b,j+b}=D_bT_{ij}D_b^*
 \qquad(i,j,b\in\Z^m).
\]
The second condition means that $T$ commutes with
$D_b\otimes S_b$, where $S_b\delta_j=\delta_{j+b}$.
Both $Q$ and the spectral multipliers in \eqref{fiber} belong
to $\calM$, since $Q_{jj}$ multiplies by $\omega(0,j)$ and
$D_b$ commutes with every $U_a$.

\begin{lemma}\label{traceresult}
The set $\Gamma=\{\xi\in\T^r:E(\{\xi\})\ne0\}$ is a subgroup
of $\T^r$. There is a faithful normal semifinite trace $\tau$
on $\calM$ for which
\begin{equation}\label{atom}
 \tau(E(\{\xi\})\otimes P_H)=\one_\Gamma(\xi)|H|
\end{equation}
for every $\xi\in\T^r$ and every measurable $H\subset\T^m$.
\end{lemma}

\begin{proof}
Let $p=E(\{0\})$. In our example $p=E_+$ has rank one.
In general $\ran p$ may have infinite dimension, since
invariance under the first $r$ shifts alone need not force
a function to be constant. To assign trace one to $p$, we
decompose $\mathcal K$ over $\mathcal D$. By the spectral
theorem (see Blackadar~\cite{Blackadar}),
\[
 \mathcal K=\int_Z^\oplus\mathcal K_z\,d\nu(z),\qquad
 \mathcal D=L^\infty(Z,\nu).
\]
The algebra $\mathcal D$ acts by scalars on each fiber and
$\mathcal D'$ consists of the decomposable operators. Since $\one$
separates $\mathcal D$, we may take its scalar spectral measure
for $\nu$. Then $\nu(Z)=1$ and $\|\one_z\|=1$ almost everywhere.
By truncating invariant functions we obtain
$\ran p=\overline{\mathcal D\one}$. Thus $p_z$ projects onto
$\C\one_z$. For $0\le B\in\mathcal D'$ and $0\le T\in\calM$, let
\[
 \operatorname{tr}_0(B)=\int_Z\Tr(B_z)\,d\nu(z),\qquad
 \tau(T)=\operatorname{tr}_0(T_{00}).
\]
Then $\operatorname{tr}_0(p)=1$. We choose a measurable
orthonormal basis $(v_j(z))$ on the fibers, completed by
zeros on finite-dimensional fibers. The formula
$\operatorname{tr}_0(B)=\sum_j\langle Bv_j,v_j\rangle$
shows that the trace is faithful and normal.

\ms
We next check that $\operatorname{tr}_0$ is invariant under
conjugation by $D_b$. Since $D_b$ normalizes $\mathcal D$,
commutes with $p$ and fixes $\one$, this follows for $B=pBp$
from $\operatorname{tr}_0(B)=\langle B\one,\one\rangle$.
To reduce to this case, let $J_j(z)u=\langle u,\one_z\rangle v_j(z)$
and $K_j=D_bJ_jD_b^*$. Then $J_j,K_j\in\mathcal D'$, $J_j=J_jp$
and $\sum_j J_jJ_j^*=\sum_j K_jK_j^*=1$. For $C=D_bBD_b^*$,
\begin{align*}
 \operatorname{tr}_0(C)
 &=\sum_j\operatorname{tr}_0(K_j^*CK_j)
   =\sum_j\operatorname{tr}_0(D_bJ_j^*BJ_jD_b^*)\\
 &=\sum_j\operatorname{tr}_0(J_j^*BJ_j)=\operatorname{tr}_0(B),
\end{align*}
where we used $J_j^*BJ_j=pJ_j^*BJ_jp$. We can now compare
the column and the row at zero. Since $T_{i0}=D_iT_{0,-i}D_i^*$
for $T\in\calM$,
\[
 \tau(T^*T)=\sum_i\operatorname{tr}_0(T_{i0}^*T_{i0})
 =\sum_i\operatorname{tr}_0(T_{0,-i}T_{0,-i}^*)=\tau(TT^*).
\]
Thus $\tau$ is a normal trace. If $\tau(T^*T)=0$, the column
at zero vanishes and covariance forces every column to vanish.
For semifiniteness, let $p_j(z)$ project onto the span of
$v_1(z),\ldots,v_j(z)$. The diagonal projections $P_j$ with
blocks $(P_j)_{kk}=D_kp_jD_k^*$ lie in $\calM$, satisfy
$\tau(P_j)\le j$ and increase strongly to the identity.
Hence the corners $P_j\calM P_j$ have $\sigma$-weakly dense
union and $\tau$ is semifinite (see Blackadar~\cite{Blackadar}).

\ms
To prove \eqref{atom}, fix $\xi\in\Gamma$ and choose a nonzero
$g\in\ran E(\{\xi\})$. Each set $\{D_bg\ne0\}$ is invariant
under the first $r$ shifts. The union over $b\in\Z^m$ is
invariant under all shifts and hence has full measure. Enumerate
these sets and define $u_\xi=D_bg/|D_bg|$ on the part of each
set not covered earlier. Then $|u_\xi|=1$ and
$U_a u_\xi=e_a(\xi)u_\xi$. Products and conjugates of these
eigenfunctions show that $\Gamma$ is a subgroup. Multiplication
by $u_\xi$ is a unitary in $\mathcal D'$ carrying $\ran p$ onto
$\ran E(\{\xi\})$. Thus $\operatorname{tr}_0(E(\{\xi\}))=
\operatorname{tr}_0(p)=1$. Now \eqref{atom} follows from
$\langle P_H\delta_0,\delta_0\rangle=|H|$.
\end{proof}

\subsection{Comparing projections}\label{comparesec}
In Figure~\ref{translatedsections} we can subtract $\tau(C)$
from both traces. If $\tau(C)=\infty$, we need a direct
comparison. For the upper segments, $Q$ keeps the first
coordinate $g\in\ran P_{H^c}$. Thus $Qu=Qf$ pairs
$f=(g,g)\in\ran L$ with $u=(g,-g)\in\ran R$.

\begin{figure}[!htb]
\centering
\includegraphics[trim=1.2pt 1.2pt 1.2pt 1.2pt,width=372.07051pt,height=223.50192pt]{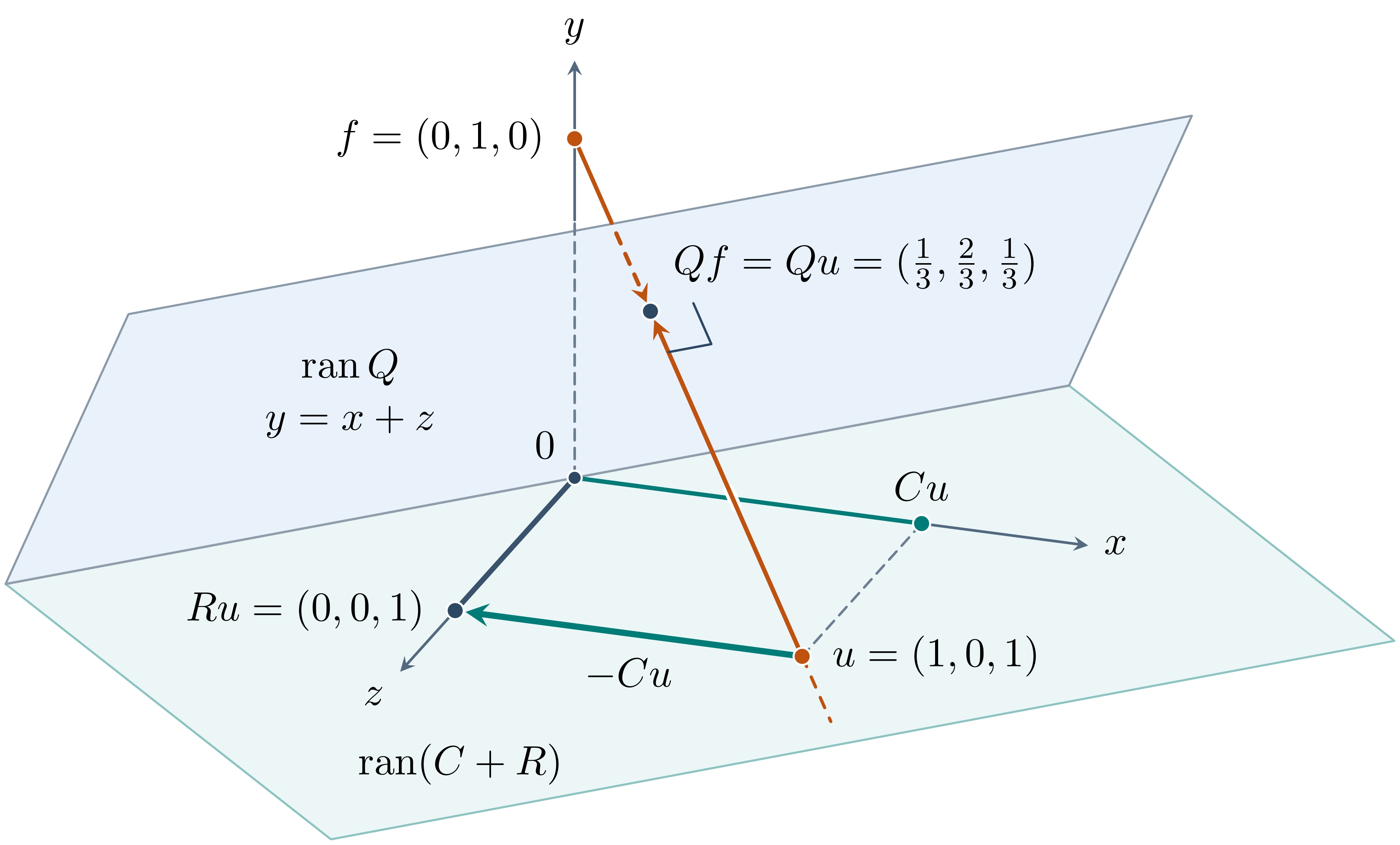}
\caption{In $\R^3$ the normal to $\ran Q$ through $f$
crosses the $xz$-plane at $u$. Since $Q(Ru)\ne Qf$, we
first solve $Qu=Qf$ and then subtract $Cu$.}
\label{normalline}
\end{figure}

\ms
In $\C^3$, let $C,L,R$ project onto the coordinate axes in
order and $Q$ onto $y=x+z$. The normal $(1,-1,1)$ yields
$\|C+L-Q\|=\|C+R-Q\|=\sqrt{2/3}$. Yet $Qf\notin Q(\ran R)$
for $f=(0,1,0)$. Indeed, the line
$f+\ker Q=\{(s,1-s,s):s\in\C\}$ has no point on the $z$-axis.
Its only point in the $xz$-plane is $u=(1,0,1)$
(Figure~\ref{normalline}).

\begin{lemma}\label{compare}
Let $C,L,R$ be mutually orthogonal projections in $\calM$ with
$\|C+L-Q\|\le\rho$ and $\|C+R-Q\|\le\rho$.
Then $\tau(L)=\tau(R)$ and there is an operator $T\in\calM$
which maps $\ran L$ onto $\ran R$ and satisfies
$\|Tf\|^2\ge(1-\rho^2)\|f\|^2$ for $f\in\ran L$.
\end{lemma}

\begin{proof}
Let $D=C+R$. By Section~\ref{gapsection}, $Q$ maps $\ran(C+L)$
and $\ran D$ bijectively onto $\ran Q$. For $f\in\ran L$, we
therefore choose the unique $u\in\ran D$ with $Qu=Qf$.
We let $Tf=Ru=u-Cu$ and extend $T$ by zero on $\ker L$.
By \eqref{pinv},
\begin{equation}\label{jump}
 T=R(Q|_{\ran D})^{-1}QL=R(DQD+1-D)^{-1}DQL\in\calM .
\end{equation}
In Figure~\ref{translatedsections} we have $Cu=0$, so
$T(g,g)=(g,-g)$. In Figure~\ref{normalline} we subtract
$Cu=(1,0,0)$ from $u$ to obtain $Tf=(0,0,1)$.
In general $f\perp Cu$ in $\ran(C+L)$, whence
\[
 \|Tf\|^2\ge\|QTf\|^2=\|Q(f-Cu)\|^2
 \ge(1-\rho^2)\big(\|f\|^2+\|Cu\|^2\big).
\]
For $h\in\ran R$, write $Qh=Q(c+f)$ with $c\in\ran C$ and
$f\in\ran L$. Then $Q(h-c)=Qf$, so $u=h-c$ and $Tf=R(h-c)=h$.
Thus the polar part $V\in\calM$ of $T$ satisfies $V^*V=L$
and $VV^*=R$, so $\tau(L)=\tau(R)$.
\end{proof}

\section{Convex bodies}\label{two}

Let $K$ be a convex body in $\R^n$ with $n\ge2$ and suppose
that $\E(\Lambda)$ is a Riesz basis in $L^2(K)$. Each time we choose
a new system of coordinates, we apply the reduction of
Section~\ref{gapsection}. We continue to denote the rescaled
body by $K$ and include its boundary in \eqref{fiber}.

\subsection{Central symmetry}\label{central}
We first show that $K$ is a polytope. Since $K$ is bounded,
Proposition~5.8 of Klee~\cite{Klee} reduces this to showing
that $C_x=\{s(y-x):s\ge0,\ y\in K\}$ is closed for every
$x\in K$. Suppose that
$v\in\overline{C_x}\setminus C_x$ for some $x\in K$.
The ray $x+sv$, $s>0$, lies outside $K$ although arbitrarily
close rays enter $K$. We would like to compare the values of
$A(t)$ on these rays. The difficulty is that \eqref{fiber}
may fail along the entire ray $x+sv$.

\begin{figure}[htbp]
\centering
\includegraphics[trim=1.2pt 1.2pt 1.2pt 1.2pt,width=414.47209pt,height=140.99014pt]{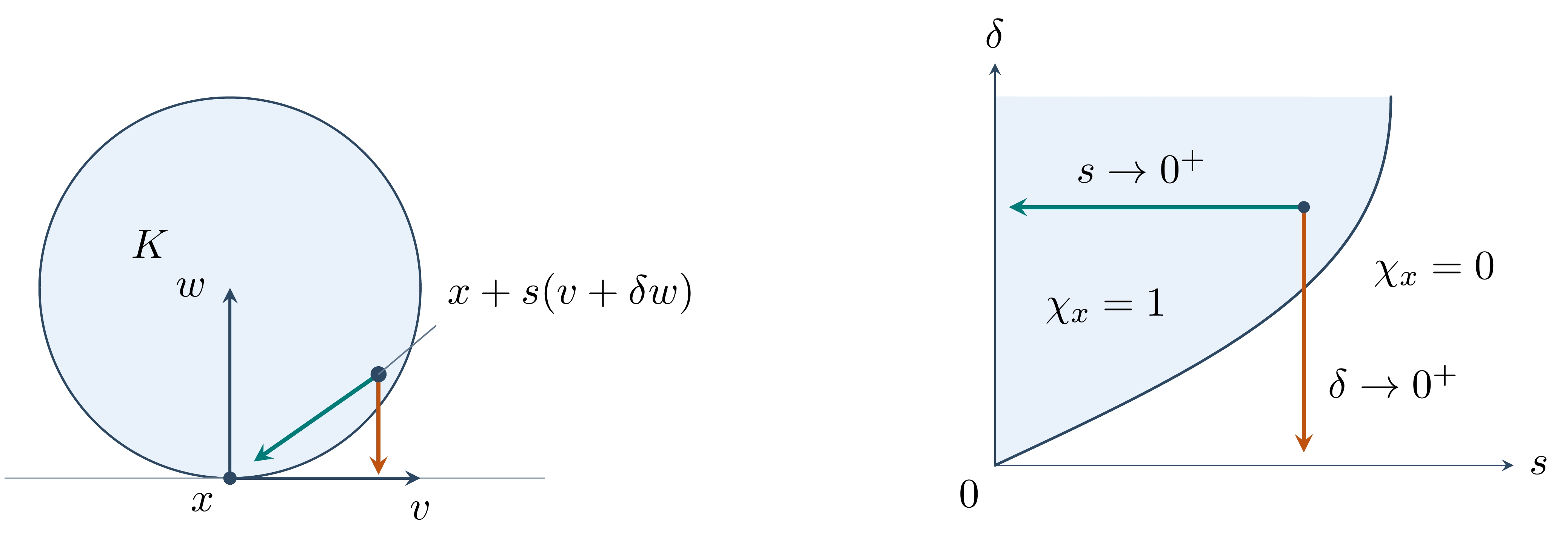}
\caption{The two orders of approach. In the shaded region
on the right, $\chi_x(s,\delta)=\one_K(x+s(v+\delta w))=1$.}
\label{coneview}
\end{figure}

\ms
Consider first the disk of radius one centered at $(0,1)$
in Figure~\ref{coneview}. In the original coordinates,
with $x=(0,0)$, $v=(1,0)$ and $w=(0,1)$, we have
\[
 x+s(v+\delta w)\in K
 \quad\Longleftrightarrow\quad s^2+(s\delta-1)^2\le1
 \quad\Longleftrightarrow\quad s(1+\delta^2)\le2\delta
 \qquad(s>0).
\]
For fixed $s>0$, the point lies outside the disk when
$\delta>0$ is small. For fixed $\delta>0$, it lies inside
the disk when $s>0$ is small. Thus the two iterated limits of
$\one_K(x+s(v+\delta w))$ differ, although we never need
to set $\delta=0$.

\ms
We return to the general case and take $r=n$ in \eqref{fiber}.
In expressions on $\R^n$ we extend $\one_K$ periodically.
For fixed $s,\delta>0$, the map $w\mapsto x+s(v+\delta w)$
is invertible on $\R^n$. The lift of the exceptional set in
\eqref{fiber} is a countable union of null sets. Its inverse
image under this map is therefore null. By Fubini's theorem we may choose
$w\in\intt K-x$ so that the estimate holds for almost every
$(s,\delta)\in(0,1)^2$. To pass to the limit under the
spectral integral, we write $y=x-\theta$ and let
\[
 \chi_y(s,\delta)=\one_K(y+s(v+\delta w)),\qquad
 b_0(y)=\lim_{s\to0^+}\lim_{\delta\to0^+}\chi_y(s,\delta),
 \qquad
 b_1(y)=\lim_{\delta\to0^+}\lim_{s\to0^+}\chi_y(s,\delta).
\]
We claim that both limits exist and that $b_0(y)\le b_1(y)$.
Near $y$ at most one translate of $K$ contributes. With
either parameter fixed, the point moves along a line, so
both inner limits exist by convexity. If
$\lim_{\delta\to0^+}\chi_y(s,\delta)=1$ at two small
positive values of $s$, then for all sufficiently small
$\delta>0$ the segment joining the two points lies in $K$.
Thus near zero the inner limit is the indicator of an interval,
possibly empty. This proves the existence of $b_0(y)$.
Interchanging $s$ and $\delta$ proves the existence of $b_1(y)$.
Now if $b_0(y)=1$, then $y\in K$ by closedness and for some
$s_0>0$ we have $y+s_0(v+\delta w)\in K$ for all small
$\delta>0$. By convexity we may replace $s_0$ by any
$s\in(0,s_0)$, so $b_1(y)=1$.

\ms
At $y=x$ the inequality is strict, just as for the disk.
Indeed, $x+sv$ lies outside the closed set $K$ for each
small $s>0$, so $b_0(x)=0$. To see that $b_1(x)=1$, fix
$\delta>0$. Since $\delta w\in\intt C_x$ and
$v\in\overline{C_x}$, we can choose $v'\in C_x$ so close
to $v$ that $\delta w+v-v'\in C_x$. Adding $v'$ and using
the convexity of the cone, we obtain $v+\delta w\in C_x$.
Thus $x+s(v+\delta w)\in K$ for all sufficiently small $s>0$.

\ms
For almost every fixed $s$, the bound \eqref{fiber} holds
for almost every $\delta$, so it passes to the inner strong
limit as $\delta\to0^+$ and then to the outer limit through
such $s$. The same reasoning applies in the reverse order.
By dominated convergence in the spectral integral, we obtain
\[
 A_i=\int_{\T^n} b_i(x-\theta)\,dE(\theta),\qquad
 \|A_i-Q\|\le\rho\qquad(i=0,1).
\]
Since $b_1-b_0\ge0$ everywhere and $b_1(x)-b_0(x)=1$,
we have $A_1-A_0\ge E(\{0\})$. Hence $\tau(A_1-A_0)\ge1$
by \eqref{atom}. On the other hand, applying Lemma~\ref{compare}
with $C=A_0$, $L=A_1-A_0$ and $R=0$, we obtain
$\tau(A_1-A_0)=0$. This contradiction proves that $K$ is
a polytope.

\ms
We next show that every facet $F$ has an opposite facet
of the same area. We choose the first axis normal to $F$
so that $K_a=F$, where $[a,b]$ is the range of the first
coordinate on $K$. We do not yet know whether $F'=K_b$
is a facet. To compare $F$ and
$F'$, we take $r=1$ in \eqref{fiber} and let $t$ increase
through $a$. For fixed $\theta$, a facet inequality involving
$u$ can hold with equality at $t=a$ only on a hyperplane
of measure zero in $u$. Thus the two one-sided limits of
$\one_{K_{t-\theta}}(u)$ agree for almost every $u$ unless
$a-\theta$ equals $a$ or $b$ modulo one. At $\theta=0$ the
section changes from $\varnothing$ to $F$ and at $\theta=a-b$
from $F'$ to $\varnothing$, up to null sets. These two
values of $\theta$ are distinct since $b-a<1$.

\ms
As before, $A(t)$ has strong limits $A^+$ and $A^-$ as
$t$ tends to $a$ from the right and left, respectively.
Approaching $a$ through the set of full measure in \eqref{fiber},
we obtain $\|A^\pm-Q\|\le\rho$. The two projections commute.
On removing their common part $C=A^+A^-$, we are left with
\[
 L=A^+-C=E(\{0\})\otimes P_F,\qquad
 R=A^--C=E(\{a-b\})\otimes P_{F'} .
\]
By Lemma~\ref{compare} and \eqref{atom},
\[
 0<|F|=\tau(L)=\tau(R)=\one_\Gamma(a-b)|F'|.
\]
In particular, $F'$ is a facet and $|F'|=|F|$. Thus $K$
and $-K$ have the same outer unit normals and the corresponding
facets have the same areas. By Minkowski's uniqueness theorem
(see Theorem~2 of Klain~\cite{Klain}), $-K$ is a translate of $K$.
This proves the central symmetry of $K$ and completes the
proof of Theorem~\ref{main} for $n=2$, since every edge is
centrally symmetric.

\subsection{Two lines}
\begin{figure}[htbp]
\centering
\includegraphics[trim=1.2pt 1.2pt 1.2pt 1.2pt,width=358.40564pt,height=140.7118pt]{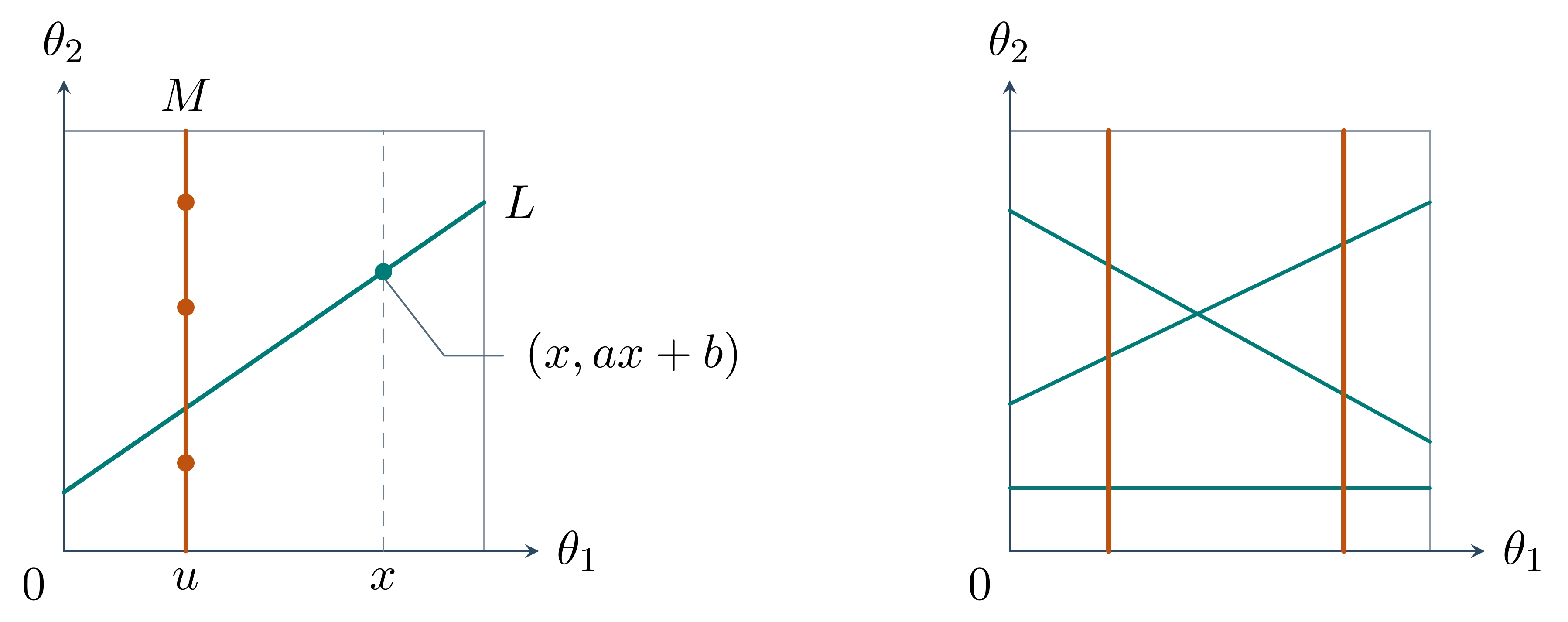}
\caption{On $L$ the first coordinate determines the second.
On $M$ the first coordinate is fixed. The two vertical lines
on the right correspond to opposite facets.}
\label{graphs}
\end{figure}

For $n\ge3$, we would like to repeat the argument within
a facet $F$. We take $r=2$ in \eqref{fiber} and choose the
first axis normal to $F$ and the second parallel to $F$.
As we move in the second direction, the sections of several
facets may change at once. We shall see that the contribution
of $F$ is supported on a vertical line $\theta_1=u$ while
the other changes occur along lines $\theta_2=a\theta_1+b$
(Figure~\ref{graphs}). To separate these contributions
we shall use the following proposition.

\ms
Let $U,V$ denote the first two shifts and $E$ their joint
spectral measure. On $\calH$ we write $E(B)$ for
$E(B)\otimes 1$, where $B\subset\T^2$ is a Borel set.
We call a joint spectral projection of $U,V$ and the $m$
coordinate shifts on $\ell^2(\Z^m)$ a \emph{polyhedral
multiplier} if the corresponding set in $[0,1)^{2+m}$ is
a finite Boolean combination of strict or weak linear
inequalities. Let $\mathcal A$ be the norm-closed unital
$*$-algebra generated by these multipliers and $Q$.
By Section~\ref{tracesection}, $\mathcal A\subset\calM$.
We shall also use the ideal $\calJ$ of $\tau$-compact
operators. For $T\in\calM$,
\[
 T\in\calJ
 \quad\Longleftrightarrow\quad
 \tau\big(\one_{[\epsilon,\infty)}(|T|)\big)<\infty
 \quad\text{for every }\epsilon>0 .
\]
By Fack and Kosaki~\cite{FK}, $\calJ$ is a norm-closed
two-sided ideal in $\calM$.

\begin{proposition}\label{transverse}
Let $M$ and $L$ be the lines $\theta_1=u$ and $\theta_2=a\theta_1+b$
in $[0,1)^2$, where $u\in[0,1)$ and $a,b\in\R$. For every
$W\in\mathcal A$, we have
\[
                 T=E(M)WE(L)\in\calJ .
\]
If $W$ is a finite linear combination of products of the generators,
then $\tau(|T|^4)<\infty$.
\end{proposition}

To estimate $\tau(|T|^4)=\tau((T^*T)^2)$ we work on the
fibers $\calH_z=\mathcal K_z\otimes\ell^2(\Z^m)$ of
Section~\ref{tracesection}. The compression of $T_z^*T_z$ to
the span of orthonormal vectors $v_1,\ldots,v_N$ is represented
by the Gram matrix of $T_zv_1,\ldots,T_zv_N$. Even at one
site we may have arbitrarily many orthonormal vectors. We
therefore need a bound for the Hilbert--Schmidt norm of this
matrix which is independent of $N$ for a fixed set of sites.

\ms
\begin{samepage}
For $f=(f_1,\ldots,f_N)\in\calH^N$, we write $f_{j,k}$
for the entry of $f_j$ at site $k$. If the columns $f_j$
belong to $\ran E(M)$, then $U$ acts on all of them by the
same scalar. Hence the products $\overline{f_{i,k}}f_{j,k}$
are $U$-invariant. This suggests computing the Gram matrix
separately on each member of a finite partition $\mathcal P$
of $X$ into $U$-invariant sets. We identify each member
with the projection $R$ which multiplies by its indicator.
Let $F_{k,R}(f)\colon\C^N\to\mathcal K$ have columns
$Rf_{j,k}$. We use the norm
\begin{equation}\label{mixed}
 H_{k,R}(f)=F_{k,R}(f)^*F_{k,R}(f),\qquad
 \|f\|_*^2=\sup_{\mathcal P}\sum_k\sum_{R\in\mathcal P}
                    \|H_{k,R}(f)\|_{\HS}.
\end{equation}
\end{samepage}
Since $\|F^*F\|_{\HS}=\|F\|_{S^4}^2$ for the Schatten class
$S^4$, the square root of each sum is a norm. Moreover,
$N^{-1/2}\Tr H\le\|H\|_{\HS}\le\Tr H$ for every positive
$N\times N$ matrix $H$. It follows that
\[
 N^{-1/2}\sum_j\|f_j\|^2\le\|f\|_*^2\le\sum_j\|f_j\|^2 .
\]
We use $\|\cdot\|_*$ also for the induced operator norm.
If we subdivide a member of $\mathcal P$, the Gram matrices
of the pieces add up to the original matrix. By the triangle
inequality the sum in \eqref{mixed} can only increase.
We may therefore use a common refinement to approximate
finitely many suprema at once.

\begin{lemma}\label{opbound}
Let $S$ be a finite linear combination of products of the
generators of $\mathcal A$, acting on each column of $f$. Then
\begin{equation}\label{uniform}
             \|Sf\|_*\le C_S\|f\|_*\qquad(f\in\calH^N),
\end{equation}
where $C_S$ is independent of $N$.
\end{lemma}

\begin{proof}
Since products and complements suffice to form all polyhedral
multipliers, we need only consider $Q$ and the multiplier
of a single linear inequality. At each site $Q$ commutes
with every $R$, so $0\le H_{k,R}(Qf)\le H_{k,R}(f)$. Hence
$\|Qf\|_*\le\|f\|_*$ by monotonicity of the eigenvalues.

\ms
To treat the inequality $h>0$, where $h$ is real and affine
on the cube, we choose $\eta>0$ so that $\eta\|h\|_\infty<1/2$.
Then $h>0$ precisely when $e^{2\pi i\eta h}$ lies in the open
upper semicircle. We are thus led to the following estimate
for a unitary $D$ on $\calH$ and an arc $J\subset\T$ of
length $0<|J|<1$.
\begin{equation}\label{arc}
 \sup_{j\in\Z}\|D^j\|_*\le \kappa
 \quad\Longrightarrow\quad \|\one_J(D)\|_*\le C\kappa^2 .
\end{equation}
To prove \eqref{arc} by transference, we need a uniform
bound for the discrete Hilbert transform in \eqref{mixed}.
By the discussion following Proposition~9.5.2 in
Pisier~\cite{Pisier}, the Hilbert transform is bounded
on $L^4(\R,S^4)$. By the equivalence recalled in Section~5
of Gillespie~\cite{Gillespie}, the discrete Hilbert transform
is therefore bounded on $\ell^2(\Z,S^4)$. For a finitely
supported sequence $(f^{(i)})$ in $\calH^N$, let
$g^{(i)}=\sum_{j\ne0}f^{(i-j)}/j$.
Applying the last bound to $F_{k,R}(f^{(i)})$, we obtain
\[
 \sum_i\|F_{k,R}(g^{(i)})\|_{S^4}^2
 \le C^2\sum_i\|F_{k,R}(f^{(i)})\|_{S^4}^2 .
\]
The constant is independent of $N$ since we may add zero
rows and columns to work in $S^4(\ell^2)$. We sum over $k,R$
using a common refinement for finitely many indices $i$
on the left. Letting this finite set increase to $\Z$, we obtain
\[
 \sum_i\|g^{(i)}\|_*^2\le C^2\sum_i\|f^{(i)}\|_*^2 .
\]
We give the transference step explicitly to keep track of the
constant (cf.\ Gillespie~\cite{Gillespie}, Sections~4 and~5).
Put $Y_N=(\calH^N,\|\cdot\|_*)$. For a trigonometric polynomial
$p(t)=\sum_{|j|\le d}c_j e^{2\pi ijt}$, extend $c$ by zero.
For every $j\ne0$, integration by parts gives
\[
 c_j=\frac{1}{2\pi i j}\int_0^1 e^{-2\pi ijt}p'(t)\,dt .
\]
Thus convolution by $c$ on $\ell^2(\Z,Y_N)$ has norm at most
$|c_0|+C\operatorname{Var}_{\T}(p)/(2\pi)$. Indeed, the kernel
$e^{-2\pi ijt}/j$ for $j\ne0$ gives the discrete Hilbert
transform conjugated by an isometric modulation, so the
preceding bound applies uniformly in $t$ and $N$.

\ms
Under the hypothesis of \eqref{arc}, set
$g_i=\one_{\{|i|\le l+d\}}D^{-i}f$ for $l\in\mathbb N$.
For $|i|\le l$ we have $(c*g)_i=D^{-i}p(D)f$. Hence
\[
 \frac{\sqrt{2l+1}}{\kappa}\|p(D)f\|_*
 \le\|c*g\|_{\ell^2(\Z,Y_N)}
 \le\left(|c_0|+\frac{C}{2\pi}\operatorname{Var}_{\T}(p)\right)
       \kappa\sqrt{2(l+d)+1}\|f\|_* .
\]
Dividing by $\sqrt{2l+1}$ and letting $l\to\infty$ gives
\[
 \|p(D)\|_*\le C'\kappa^2
     \big(\|p\|_\infty+\operatorname{Var}_{\T}(p)\big)
\]
with $C'$ independent of $N$. The Fej\'er means
of $\one_J$ have supremum norm at most one and total variation
at most two. They converge to $\one_J$ off the endpoints
and to $1/2$ at the endpoints. To include an endpoint
we move it outward by a distance tending to zero, and to
exclude it we move it inward. First take the Fej\'er limit
for each modified arc. The resulting symbols, with half
values at the modified endpoints, then converge pointwise
to $\one_J$, including at the original endpoints. Both
strong limits preserve the bound, since the norms are
equivalent for fixed $N$. This proves \eqref{arc}.

\ms
It remains to bound the powers of the multiplier
$D=e^{2\pi i\eta h}$. Since $h$ is affine, it is enough to
bound $e^{2\pi i t\theta}$ in one coordinate, uniformly for
$t\in\R$. For integer $t$, the norm is one since $U$ commutes
with every $R$, conjugation by $V$ permutes the partitions
and the remaining shifts permute the sites. It therefore
suffices to consider $0\le t<1$. For $0\le\theta<1$,
\[
 e^{2\pi i t\theta}=1+2\pi i t\int_0^1
            e^{2\pi i tv}\one_{[v,1)}(\theta)\,dv .
\]
Applying \eqref{arc} to the coordinate shift, we obtain the
bound $1+2\pi C$. Consequently $\sup_j\|D^j\|_*\le(1+2\pi C)^{m+2}$.
We now apply \eqref{arc} to $D$ itself, taking $J=(0,1/2)$
for $h>0$ and $J=[0,1/2)$ for $h\ge0$. This proves
\eqref{uniform}.
\end{proof}

We return to the two lines in Figure~\ref{graphs}. On $L$
the first coordinate determines the second, which allows us
to bound $\|E(L)f\|_*$ from above. On $M$ it is constant,
so we can compute $\|Tf\|_*$ exactly.

\begin{lemma}\label{grambound}
Let $L,M$ be as in Proposition~\ref{transverse}. For
$f\in\calH^N$, let $G_z(f)$ be the Gram matrix of the columns
$f_j(z)$ in $\calH_z$. If the columns belong to $\ran E(L)$
and are supported on a finite set of sites $F$, then
\[
 \|f\|_*^2\le\sqrt{\#F}\int_Z\|G_z(f)\|_{\HS}\,d\nu(z).
\]
If the columns belong to $\ran E(M)$, then
$\|f\|_*^2=\sum_j\|f_j\|^2$.
\end{lemma}

\begin{proof}
Suppose first that the columns belong to $\ran E(L)$.
To compute $H_{k,R}(f)$ on the fibers, we would like to
replace $R$ in $\langle Rx,y\rangle$ by a multiplier in
$\mathcal D$. The projection $R$ commutes with $U$ but
need not commute with $V$. We can nevertheless average
over the powers of $V$, since $V=\psi(U)$ on $\ran E(L)$
in $\mathcal K$, where
$\psi(e^{2\pi i t})=e^{2\pi i(at+b)}$ for $0\le t<1$.
Since $R$ commutes with $\psi(U)$, for $x,y$ in this subspace
we have
\[
 \langle V^{-j}RV^jx,y\rangle
 =\langle R\psi(U)^jx,\psi(U)^jy\rangle=\langle Rx,y\rangle .
\]
Now $V^{-j}RV^j$ multiplies by $V^{-j}(R\one)$. Since
$U$ fixes $R\one$, the joint spectral theorem implies that
\[
 \frac1l\sum_{j=0}^{l-1}V^{-j}(R\one)
 \longrightarrow E(\{0\})R\one\quad\text{in }L^2(X,\mu).
\]
These averages take values in $[0,1]$, so the multiplication
operators converge strongly on bounded functions and hence
on $\mathcal K$. The limit belongs to $\mathcal D$. If its
value on $\mathcal K_z$ is $b_R(z)$, then $\sum_R b_R(z)=1$
almost everywhere.

\ms
Let $G_{k,z}$ be the Gram matrix of the columns $f_{j,k}(z)$.
Taking $x=f_{j,k}$ and $y=f_{i,k}$ in the preceding inner
product and using $\langle Rx,Ry\rangle=\langle Rx,y\rangle$,
we obtain
\[
 H_{k,R}(f)=\int_Z b_R(z)G_{k,z}\,d\nu(z),\qquad
 \sum_{k,R}\|H_{k,R}(f)\|_{\HS}
 \le\int_Z\sum_{k\in F}\|G_{k,z}\|_{\HS}\,d\nu(z).
\]
Since $\sum_kG_{k,z}=G_z(f)$ and $\Tr(G_{k,z}G_{l,z})\ge0$,
we have by the Cauchy--Schwarz inequality
\[
 \Big(\sum_{k\in F}\|G_{k,z}\|_{\HS}\Big)^2
 \le\#F\sum_{k\in F}\Tr(G_{k,z}^2)
 \le\#F\,\Tr(G_z(f)^2).
\]
Taking the supremum over $\mathcal P$ proves the first assertion.

\ms
For columns in $\ran E(M)$, the matrix function
$H_k=(\overline{f_{i,k}}f_{j,k})_{i,j}$ is $U$-invariant.
If $R$ multiplies by $\one_A$, then $H_{k,R}(f)=\int_A H_k\,d\mu$.
We claim that
\[
 \sup_{\mathcal P}\sum_{R\in\mathcal P}\|H_{k,R}(f)\|_{\HS}
 =\int_X\|H_k\|_{\HS}\,d\mu
 =\sum_j\|f_{j,k}\|^2 .
\]
The triangle inequality bounds the supremum by the integral.
For a simple $U$-invariant matrix function the partition into
level sets attains this bound. The first equality follows by
approximation, since either side changes by at most the $L^1$
error in the Hilbert--Schmidt norm. For the second equality,
$\|H_k\|_{\HS}=\Tr H_k$ since $H_k$ is positive and has rank
at most one. We sum over $k$ using common refinements as in
Lemma~\ref{opbound}.
\end{proof}

\begin{proof}[Proof of Proposition~\ref{transverse}]
Suppose first that $W$ is a finite linear combination of
products of the generators. Since $E(L)$ and $E(M)$ are
polyhedral multipliers, \eqref{uniform} holds for $T$ with
a constant $C_T$ independent of $N$. Let $A=T^*T$ and let
$\chi_F$ project onto the sites in a finite set $F\subset\Z^m$.
We first show that for almost every $z$,
\begin{equation}\label{count}
 \|\chi_F A_z\chi_F\|_{\HS}^2
 =\sum_{i,j\in F}\|(A_z)_{ij}\|_{\HS}^2\le C_T^4\,\#F .
\end{equation}
If $f$ is supported on $F$, so is $E(L)f$ and
$0\le G_z(E(L)f)\le G_z(f)$. Since $T=TE(L)$, we may
apply Lemma~\ref{grambound} to $Tf$ and $E(L)f$ to obtain
\[
 \int_Z\sum_j\|T_z f_j(z)\|^2\,d\nu(z)
 =\|Tf\|_*^2\le C_T^2\|E(L)f\|_*^2
 \le C_T^2\sqrt{\#F}\int_Z\|G_z(f)\|_{\HS}\,d\nu(z).
\]

\ms
To deduce \eqref{count}, we first consider a finite-dimensional
compression. As in Section~\ref{tracesection}, we choose a
measurable orthonormal basis $(v_i(z))$ of $\chi_F\calH_z$,
adding zeros on finite-dimensional fibers. The compression
of $A_z$ to the first $N$ vectors has matrix
\[
 B_N(z)=\big(\langle T_zv_j(z),T_zv_i(z)\rangle\big)_{i,j=1}^N .
\]
Taking $f_j=v_j$ would yield $\Tr B_N$ in the integrand.
We need $\Tr(B_N^2)$, so we use the columns of $B_N^{1/2}$
as coefficients. Suppressing $z$ in the vectors and matrices,
we have
\[
 f_j=\sum_{i=1}^N(B_N^{1/2})_{ij}v_i,\qquad
 G_z(f)=B_N,\qquad
 G_z(Tf)=B_N^{1/2}B_N B_N^{1/2}=B_N^2 .
\]
If $v_i=0$, the corresponding row and column of $B_N^{1/2}$
vanish. The $f_j$ are measurable and bounded since the square
root is continuous and $\|B_N(z)\|\le\|T\|^2$ almost everywhere.
Taking the trace of $G_z(Tf)$, we obtain
$\sum_j\|T_z f_j(z)\|^2=\|B_N(z)\|_{\HS}^2$. Since $T$
acts fiberwise, we may restrict both integrals to any
measurable set $D\subset Z$ by applying the inequality to
$\one_D f$. Thus
\[
 \int_D\|B_N(z)\|_{\HS}^2\,d\nu(z)
 \le C_T^2\sqrt{\#F}\int_D\|B_N(z)\|_{\HS}\,d\nu(z).
\]
Since $D$ is arbitrary, $\|B_N(z)\|_{\HS}\le C_T^2\sqrt{\#F}$
almost everywhere. The pairs $(F,N)$ form a countable set,
so the bound holds for all of them outside a single null set.
To obtain \eqref{count}, we use Parseval's identity and
the monotonicity of the partial sums.
\[
 \|\chi_F A_z\chi_F\|_{\HS}^2
 =\sum_{i,j\ge1}|\langle A_zv_j(z),v_i(z)\rangle|^2
 =\lim_{N\to\infty}\|B_N(z)\|_{\HS}^2\le C_T^4\,\#F .
\]

\begin{figure}[!b]
\centering
\includegraphics[trim=1.2pt 1.2pt 1.2pt 1.2pt,width=332.45793pt,height=96.64288pt]{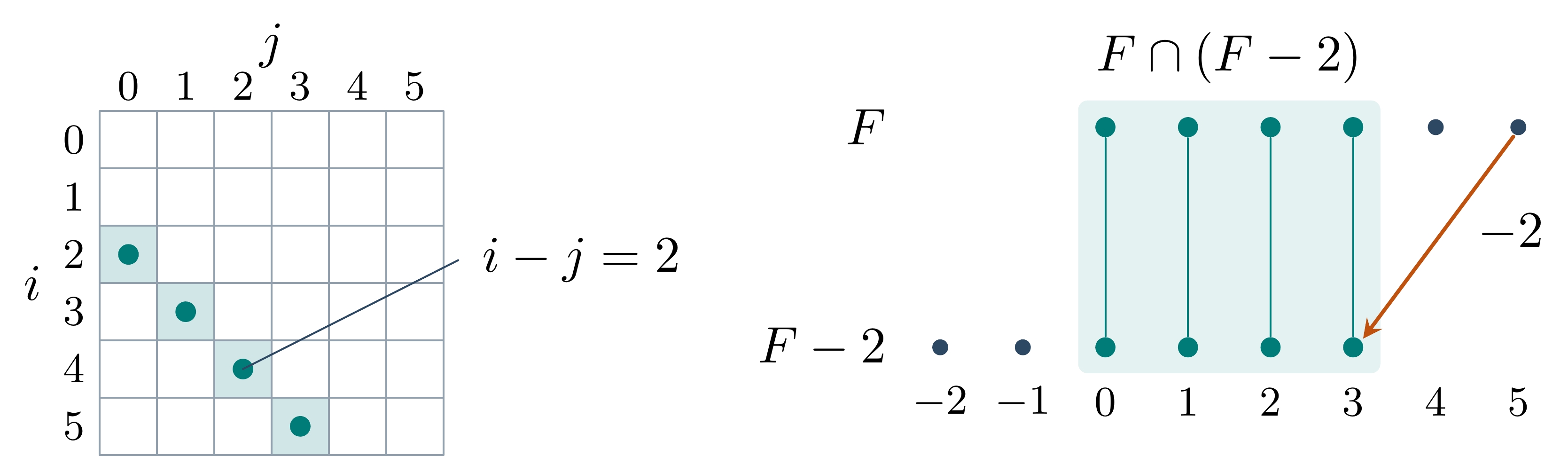}
\caption{For $F=\{0,\ldots,5\}$ the diagonal $i-j=2$ has $\#(F\cap(F-2))=4$ blocks.}
\label{diagonals}
\end{figure}

\ms
To compute $\tau(A^*A)$ we need only the column of $A$ at
zero. We group the blocks in \eqref{count} along the diagonals
$i-j=h$ (Figure~\ref{diagonals}). Each block on a fixed
diagonal contributes the same amount. Indeed, by covariance
and the invariance of $\operatorname{tr}_0$ under conjugation
by $D_j$,
\[
 \int_Z\|(A_z)_{j+h,j}\|_{\HS}^2\,d\nu(z)
 =\operatorname{tr}_0(A_{j+h,j}^*A_{j+h,j})
 =\operatorname{tr}_0(A_{h0}^*A_{h0})=a_h .
\]
There are $\#(F\cap(F-h))$ choices of $j$ for which both
$j$ and $j+h$ belong to $F$. Integrating \eqref{count},
we therefore obtain
\[
 \sum_{h\in F-F}\#(F\cap(F-h))\,a_h
 =\int_Z\|\chi_F A_z\chi_F\|_{\HS}^2\,d\nu(z)\le C_T^4\,\#F .
\]
For the cubes $F_l=[-l,l]^m\cap\Z^m$ and each fixed $h$,
we have
\[
 \frac{\#(F_l\cap(F_l-h))}{\#F_l}
 =\prod_{i=1}^m\Big(1-\frac{|h_i|}{2l+1}\Big)_+\longrightarrow1 .
\]
Taking $F=F_l$ and dividing by $\#F_l$, we obtain by
Fatou's lemma, for every $\epsilon>0$,
\[
 \epsilon^4\tau(\one_{[\epsilon,\infty)}(|T|))
 \le\tau(|T|^4)=\tau(A^*A)=\sum_h a_h\le C_T^4 .
\]
Thus $E(M)WE(L)\in\calJ$. Since $\calJ$ is norm closed,
the inclusion extends to every $W\in\mathcal A$.
\end{proof}

\begin{remark}
The fourth moment may be infinite for a norm limit.
Let $\gamma=\sqrt2/100$, $q=50$ and $g=\one_{[0,\gamma)}$ on $\T$.
Since $0\le\gamma\lceil n/\gamma\rceil-n<\gamma<1/4$,
the one-quarter theorem of Kadets~\cite{Kadets} and dilation
yield a Riesz basis on the centered interval of length
$\gamma$ with indices $\lceil n/\gamma\rceil$, $n\in\Z$.
Thus $\Lambda=\{\lceil n/\gamma\rceil:n\in\Z\}^2\times q\Z$
indexes a Riesz basis on the centered box of side lengths
$\gamma,\gamma,1/q$. For $(x,y,s)\in\T^2\times(\Z/q\Z)$, let
\[
 \omega_{x,y,s}(a,b,k)=g(x+a\gamma)g(y+b\gamma)\one_{\{q\mid k+s\}} .
\]
Then $\omega_{0,0,0}=\one_\Lambda$, since $g(a\gamma)=1$
precisely when $a=\lceil n/\gamma\rceil$ for some $n\in\Z$.
We approach $x$ and $y$ from the right by multiples of
$\gamma$ modulo one. By right continuity of $g$, each
$\omega_{x,y,s}$ is a limit of translates of $\one_\Lambda$.
Density also makes this Borel map injective, so its inverse
on the image is Borel. For $\mu$ we take the image of
normalized Haar measure.
By Fourier series, the first two shifts fix only functions
of $s$ and all three shifts fix only constants.

\ms
For each $s$, the projection $P_{a,b}=E(\{\gamma(a,b)\bmod 1\})$
has range $\C e_{(a,b)}$ in $L^2(\T^2)$. At site $k$ the
matrix entry of $Q$ from $e_{(j,0)}$ to $e_{(0,j)}$ is
$\one_{\{q\mid k+s\}}|\widehat g(j)|^2$. Since $\gamma$ is
irrational, $\widehat g(j)\ne0$ for $j\ge1$. Thus
$T_j=|\widehat g(j)|^{-2}P_{0,j}QP_{j,0}$ is a partial
isometry. Since singletons are polyhedral, $T_j\in\mathcal A$.
At site zero the initial projection has rank $\one_{\{s=0\}}$,
so $\tau(T_j^*T_j)=1/q$. The initial spaces are pairwise
orthogonal and so are the ranges. Hence the series
$W=\sum_{j\ge1}j^{-1/4}T_j$ converges in operator norm.
For $M=\{\theta_1=0\}$ and $L=\{\theta_2=0\}$ we obtain
\[
 E(M)WE(L)=W\in\mathcal A,\qquad
 \tau(|W|^4)=\sum_{j\ge1}\frac{\tau(T_j^*T_j)}{j}
           =\frac1q\sum_{j\ge1}\frac1j=\infty .
\]
\end{remark}

\subsection{Facet symmetry}
\begin{figure}[htbp]
\centering
\includegraphics[trim=1.2pt 1.2pt 1.2pt 1.2pt,width=389.30133pt,height=145.19615pt]{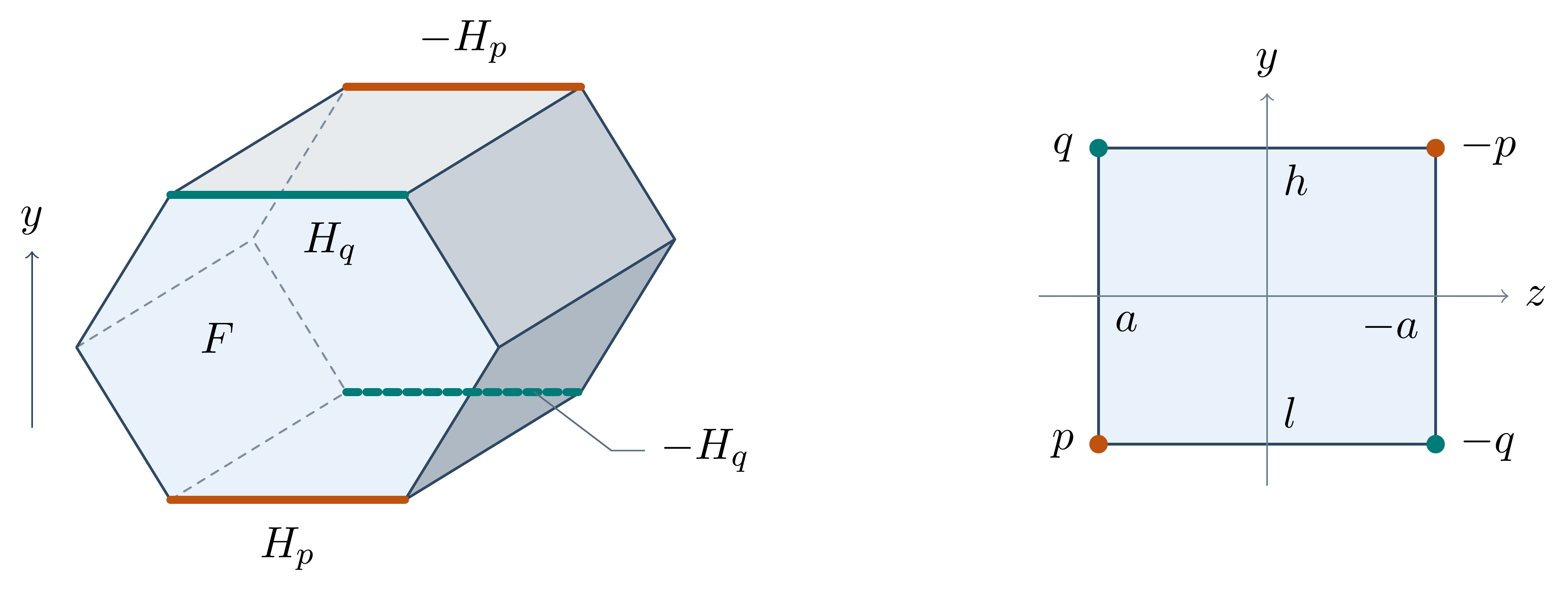}
\caption{A prism and its projection onto the $(z,y)$-plane.
The two highlighted edges of $F$ project to $p$ and $q$.
The reflected edges project to $-p$ and $-q$.}
\label{prism}
\end{figure}

We return to the proof of Theorem~\ref{main}. Let $F$ be
a facet of $K$. By the argument in Section~\ref{central},
it suffices to show that each facet of $F$ has an opposite
facet of the same area. We center $K$ at the origin and
choose one of the facets of $F$. In orthonormal coordinates
$(z,y,u)$, $u\in\R^{n-2}$, we may assume that $z$ attains
its minimum $a$ on $F$ and that $y$ attains its minimum on
$F$ along the chosen face. Thus $F$ and $-F$ lie in the
planes $z=a$ and $z=-a$, respectively. Let $[l,h]$ be the
range of $y$ on $F$. We write
\[
 p=(a,l),\quad q=(a,h),\qquad
 H_p=\{u:(a,l,u)\in K\},\quad H_q=\{u:(a,h,u)\in K\}.
\]
Let $\alpha=|H_p|$ and $\beta=|H_q|$. By our choice of
the $y$ axis, $\alpha>0$. We wish to prove that $\beta=\alpha$.
As $y$ increases, we pass from $p$ to $q$ on $F$ and
from $-q$ to $-p$ on $-F$ (Figure~\ref{prism}).
The four points are distinct modulo one since $0<-2a<1$
and $0<h-l<1$.

\ms
\begin{samepage}
We apply \eqref{fiber} with $r=2$. To isolate $F$ and $-F$
we first take one-sided limits in the $z$ direction, as
in Section~\ref{central}. We then take one-sided limits in
the $y$ direction to compare the sections at $l$ and $h$.
Thus for $t\in\T^2$ and $\sigma,s\in\{+,-\}$, we consider
\begin{equation}\label{fourlimits}
 A_{\sigma,s}=
 \lim_{\delta\to0^+}\lim_{\eta\to0^+}
 A\big(t+(\sigma\eta,s\delta)\big).
\end{equation}
\end{samepage}
To see that the limits exist, let $(z,y)=t-\theta$. For each
of the finitely many relevant translates of $K$, the facet
inequalities have the form
\[
 c(z+\sigma\eta)+b(y+s\delta)+\langle v,u\rangle\le d .
\]
We need only consider the case of equality at $\eta=\delta=0$.
Since $\eta$ tends to zero first, the inequality then holds
in the limit precisely when $bs<0$ or when $b=0$ and
$c\sigma\le0$. The limiting symbols are therefore polyhedral.
By dominated convergence the four limits exist in the strong
operator topology and are commuting projections in $\mathcal A$.
For each $t$, Fubini's theorem allows us to take both limits
through parameters satisfying \eqref{fiber} for all four
pairs of signs. Hence $\|A_{\sigma,s}-Q\|\le\rho$.

\ms
For fixed $s$, we remove the common part of $A_{+,s}$
and $A_{-,s}$. As in Lemma~\ref{compare}, let
\[
 C_s=A_{+,s}A_{-,s},\qquad L_s=A_{+,s}-C_s,\qquad R_s=A_{-,s}-C_s .
\]
For fixed $\theta$, equality with $v\ne0$ occurs only on a
hyperplane of measure zero in $u$. If $b\ne0$, the limit
is independent of $\sigma$. Hence only the supporting planes
$z=a$ and $z=-a$ can contribute, modulo one. Thus, if
$\ell_s(y,u)=\lim_{\delta\to0^+}\one_K(a,y+s\delta,u)$,
the symbols of $L_s$ and $R_s$ are respectively
\[
 \one_{\{z=a\}}\ell_s(y,u),\qquad
 \one_{\{z=-a\}}\ell_{-s}(-y,-u).
\]
Indeed, reflection takes $y+s\delta$ to $-y-s\delta$.

\ms
We next compare the two signs of $s$. Applying the argument
of Section~\ref{central} within $F$, we obtain for each $y$
and almost every $u$
\[
 \ell_+(y,u)-\ell_-(y,u)
 =\one_{\{y=l\}}\one_{H_p}(u)-\one_{\{y=h\}}\one_{H_q}(u).
\]
Substituting $(z,y)=t-\theta$ and using reflection for $-F$,
we obtain
\begin{align}
 L_+-L_-&=E(\{t-p\})\otimes P_{H_p}-E(\{t-q\})\otimes P_{H_q},\label{lower}\\
 R_+-R_-&=E(\{t+q\})\otimes P_{-H_q}-E(\{t+p\})\otimes P_{-H_p}.\label{upper}
\end{align}
By Lemma~\ref{compare}, we have $\tau(L_s)=\tau(R_s)$ for
each $s$. If these traces were finite, we could subtract
the two equalities to obtain
\begin{equation}\label{balance}
                 \tau(L_+-L_-)=\tau(R_+-R_-).
\end{equation}
By \eqref{atom}, the differences in \eqref{lower} and
\eqref{upper} have support of finite trace. The individual
traces, however, may be infinite. To justify \eqref{balance},
we shall show that the two isomorphisms in Lemma~\ref{compare}
differ by a $\tau$-compact operator. This will allow us to
reduce the comparison to projections of finite trace.

\ms
Let $D_s=A_{-,s}=C_s+R_s$. For $f\in\calH$, let $X_sf$
be the unique solution of $Qu=Qf$ in $\ran D_s$. As in
Lemma~\ref{compare}, we obtain the isomorphism $T_s$ by
restricting $X_s$ to $\ran L_s$ and projecting onto $\ran R_s$.
By \eqref{pinv} and \eqref{jump},
\[
 X_s=(Q|_{\ran D_s})^{-1}Q=(D_sQD_s+1-D_s)^{-1}D_sQ,\qquad
 T_s=R_sX_sL_s .
\]
Since $D_sQD_s+1-D_s\ge(1-\rho^2)1$, we have $X_s\in\mathcal A$.
For brevity we write $\Delta Y=Y_+-Y_-$. We claim that
$\Delta T\in\calJ$. Since $\Delta L,\Delta R\in\calJ$,
it suffices to show that $R_+\Delta X\in\calJ$. To this end
we express $\Delta X$ in terms of $\Delta D$. As $QX_-f=Qf$,
uniqueness implies $X_+X_-=X_+$. Using also $D_sX_s=X_s$
and $X_sD_s=D_s$, we obtain
\[
 \Delta X=-(1-X_+)D_-X_-=(1-X_+)(\Delta D)X_- .
\]
We are now in the situation of Figure~\ref{graphs}.
Indeed, by \eqref{fourlimits}, a change in $D_s$ can occur,
up to a null set in $u$, only if $v=0$, $b\ne0$ and
$c(t_1-\theta_1)+b(t_2-\theta_2)=d'$, where $d'$ accounts
for the finitely many relevant lattice translates of the
facet inequalities. Hence $\Delta D$ is supported on a
finite union $G$ of affine graphs. On the
other hand, $R_+$ is supported on the vertical line $M$
where $t_1-\theta_1=-a$ modulo one. Proposition~\ref{transverse}
applies to $G$ as well as to a single graph, since $\calJ$
is an ideal and $E(G_1\cup G_2)=E(G_1)+E(G_2)-E(G_1)E(G_2)$.
With $W=1-X_+$ we obtain
\[
 R_+\Delta X=R_+E(M)(1-X_+)E(G)(\Delta D)X_-\in\calJ .
\]
Consequently,
\[
 \Delta T=R_+(\Delta X)L_++R_+X_-(\Delta L)
                +(\Delta R)X_-L_-\in\calJ .
\]
By Lemma~\ref{compare}, $T_s^*T_s+1-L_s\ge(1-\rho^2)1$.
Hence the polar part $V_s$ of $T_s$ satisfies
\[
 V_s=T_s(T_s^*T_s+1-L_s)^{-1/2},\qquad
 V_s^*V_s=L_s,\qquad V_sV_s^*=R_s .
\]
Since $\Delta T,\Delta L\in\calJ$, continuous functional
calculus in $\calM/\calJ$ yields $\Delta V\in\calJ$.

\begin{figure}[htbp]
\centering
\includegraphics[trim=1.2pt 1.2pt 1.2pt 1.2pt,width=322.53123pt,height=94.42783pt]{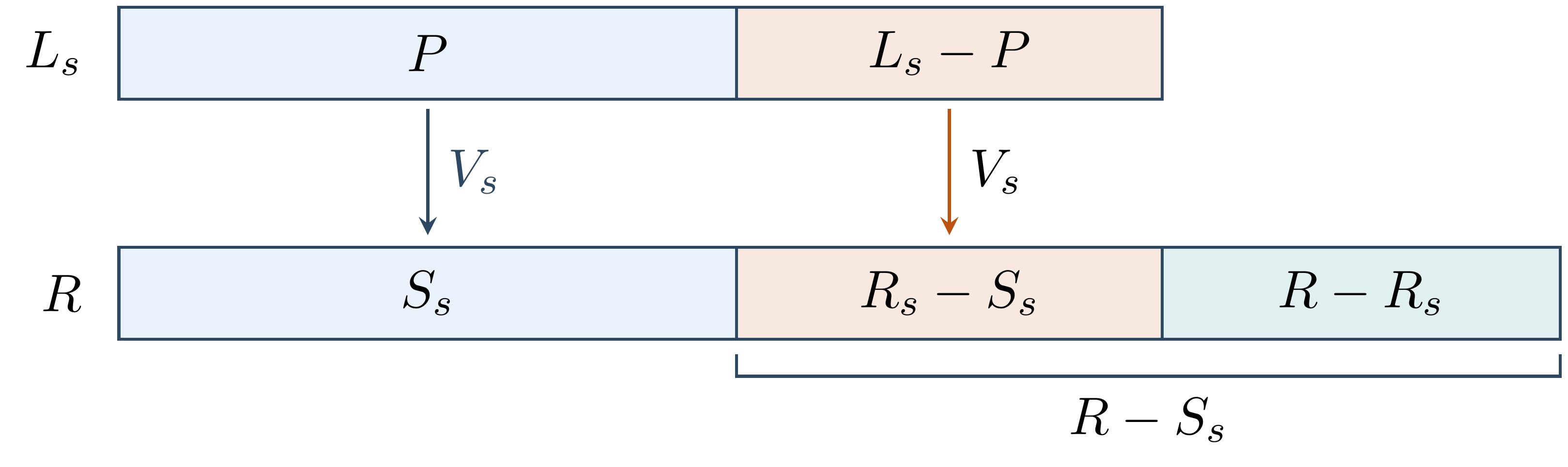}
\caption{The map $V_s$ takes $\ran(L_s-P)$ isometrically
onto $\ran(R_s-S_s)$. The two blocks to the right of $S_s$
form $R-S_s$.}
\label{remainders}
\end{figure}

\ms
We can now make $V_+$ and $V_-$ close on the intersection
of their initial spaces by removing a projection of finite
trace. To this end, let
\[
 L_0=L_+L_-,\qquad
 P=L_0-\one_{[1/4,\infty)}\big(|(\Delta V)L_0|\big).
\]
The spectral projection is dominated by $L_0$ and has finite
trace since $(\Delta V)L_0\in\calJ$. It follows from
\eqref{lower} that
\[
 \|(\Delta V)P\|\le\tfrac14,\qquad
 \tau(L_s-P)=\tau\big(L_s(1-L_{-s})\big)+\tau(L_0-P)<\infty .
\]
The projections $S_s=V_sPV_s^*$ onto the images of $\ran P$
may still have infinite trace. We therefore compare their
orthogonal complements in the range of $R=R_++R_--R_+R_-$
(Figure~\ref{remainders}). Since $R-R_s=R_{-s}(1-R_s)$ and
$V_s^*V_s=L_s$, it follows from \eqref{upper} that
\begin{align*}
 R-S_s&=(R-R_s)+V_s(L_s-P)V_s^*,\\
 \tau(R-S_s)&=\tau(R-R_s)+\tau(L_s-P)<\infty .
\end{align*}

\ms
It remains to prove that $\tau(R-S_+)=\tau(R-S_-)$. We
chose $P$ so that the distance between these projections
would be less than one. Indeed, since
$S_+-S_-=(\Delta V)PV_+^*+V_-P(\Delta V)^*$,
\[
 \|(R-S_+)-(R-S_-)\|=\|S_+-S_-\|
 \le 2\|(\Delta V)P\|\le\tfrac12 .
\]
Thus $R-S_+$ maps $\ran(R-S_-)$ isomorphically onto
$\ran(R-S_+)$ by Section~\ref{gapsection}. The equality of
the traces follows by polar decomposition. All terms in
the two expressions for $\tau(R-S_s)$ are finite, so we
can now subtract to obtain \eqref{balance}, namely
\begin{align*}
 \tau(L_+-L_-)
 &=\tau(L_+-P)-\tau(L_--P)\\
 &=\tau(R-R_-)-\tau(R-R_+)\\
 &=\tau(R_+-R_-).
\end{align*}

\ms
Since \eqref{balance} holds for every $t$, we may take
$t=p$. Then the first term in \eqref{lower} has trace
$\alpha$ by \eqref{atom}. More precisely, from \eqref{lower}
and \eqref{upper} we obtain
\begin{align*}
 \tau(L_+-L_-)&=\alpha-\one_\Gamma(p-q)\beta,\\
 \tau(R_+-R_-)&=\one_\Gamma(p+q)\beta-\one_\Gamma(2p)\alpha .
\end{align*}
Equating the two expressions by \eqref{balance}, we obtain
\[
 \alpha\big(1+\one_\Gamma(2p)\big)
 =\beta\big(\one_\Gamma(p-q)+\one_\Gamma(p+q)\big).
\]
Since $\alpha>0$, at least one of $p-q,p+q$ belongs to
$\Gamma$. Their sum is $2p$. As $\Gamma$ is a subgroup
by Lemma~\ref{traceresult}, the other point belongs to
$\Gamma$ if and only if $2p\in\Gamma$. The two coefficients
are therefore equal and positive, so $\alpha=\beta$.
Thus every facet of $F$ has an opposite facet of the same
area. As in Section~\ref{central}, we apply Minkowski's
uniqueness theorem in the affine span of $F$ to conclude
that $F$ is centrally symmetric. This proves Theorem~\ref{main}.
\hfill$\square$

\begin{proof}[Proof of Theorem~\ref{factor}]
Since $(\overline I\setminus I)\times B$ is null, the same
basis works on $\overline I\times B$. We apply
Theorem~\ref{main} to this convex body.
Projecting onto the last $d$ coordinates, we see that $B$
is a centrally symmetric polytope. If $F$ is a facet of $B$,
then $\overline I\times F$ is a facet of the cylinder and
is therefore centrally symmetric. Its projection $F$ is
centrally symmetric as well. For $d=1$, we use the usual
Fourier basis on the interval $B$. For $d=2,3$, all faces
of $B$ of dimension at most $d-2$ are segments or points,
so (i) follows from Debernardi and Lev~\cite{DL}. In case
(ii), the affine image of $B$ has rational vertices and
retains both symmetry properties. By the corollary following
Theorem~1 in Kolountzakis~\cite{Kol}, the image admits a
Riesz basis of exponentials. The same
holds for $B$ by affine invariance (see Debernardi and
Lev~\cite{DL}).
\end{proof}

\begin{figure}[!htbp]
\centering
\includegraphics[trim=1.2pt 1.2pt 1.2pt 1.2pt,width=354.9775pt,height=140.00975pt]{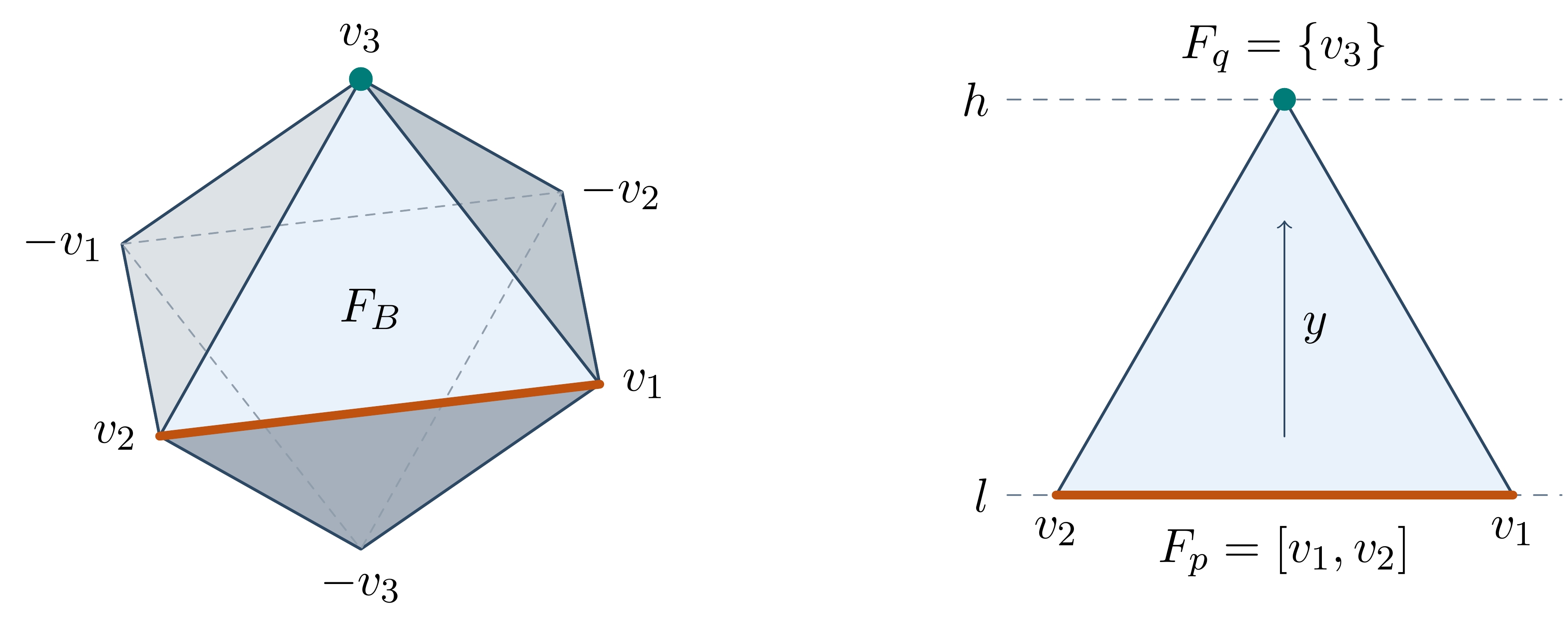}
\caption{The facet $F_B$ of the octahedron has an edge at
$y=l$ and a single vertex at $y=h$. In the cylinder the
corresponding sections are a rectangle and a segment.}
\label{octa}
\end{figure}

\ms
The regular octahedron in Figure~\ref{octa} illustrates
why we had to compare faces within a facet. Its opposite
facets have equal areas. Let $v_1,v_2,v_3$ be the standard
unit vectors in $\R^3$ and let $B$ have vertices
$\pm v_1,\pm v_2,\pm v_3$. On the facet $F_B$ with vertices
$v_1,v_2,v_3$ we choose the $y$ axis in the direction
$w=(2v_3-v_1-v_2)/\sqrt6$. Since
\[
 \langle w,v_1\rangle=\langle w,v_2\rangle=-1/\sqrt6,\qquad
 \langle w,v_3\rangle=2/\sqrt6 ,
\]
the minimum of $y$ is attained on the edge $F_p=[v_1,v_2]$
and the maximum only on $F_q=\{v_3\}$. In the facet
$\overline I\times F_B$ the corresponding sections are a
rectangle of area $\sqrt2\,|I|$ and a segment of area zero.
Thus $\alpha=\beta$ is impossible even after rescaling.
By Theorem~\ref{main}, neither $B$ nor $I\times B$ admits
a Riesz basis of exponentials.

\section{Measurable factors}\label{line}

Let $B\subset\R^d$ be bounded and measurable with $|B|>0$
and suppose that $L^2(I\times B)$ admits a Riesz basis of
exponentials. We first prove the estimate for $Z_B$ stated
in the introduction. As in Section~\ref{gapsection}, we rescale
$B\times I$ to $S\times I'$ and fix a Borel representative
of $S$. Taking $r=d$ and $m=1$ in \eqref{fiber}, we obtain
$A(t)=E(t-S)\otimes P$, where $P=P_{I'}$. We write
$c=1-\rho^2>0$.

\ms
If $x\in S$ and $x+h\notin S$, the points entering $S$
under the same translation form the set $S^c\cap(S-h)$.
We shall estimate the size of these sets using a measure
which depends on $x$ but is independent of $h$.

\begin{proposition}\label{transfer}
There is a set $G\subset\T^d$ of full measure with the
following property. For $D\in\{S,S^c\}$ and $x\in G\cap D$,
there is a finite positive Borel measure $\lambda_x$ carried
by $D^c$ for which
\begin{equation}\label{transferbound}
 \lambda_x(\T^d)\le 1-c,\qquad
 \lambda_x(D-h)\ge c\quad\text{whenever }x+h\in G\cap D^c .
\end{equation}
In particular,
\[
 x\in G\cap D\cap\overline{G\cap D^c}
 \quad\Longrightarrow\quad \lambda_x(D^c\cap\partial D)\ge c .
\]
\end{proposition}

\begin{proof}
Let $G$ be a set of full measure on which \eqref{fiber} holds.
For $D=S$, let $A_D(t)=A(t)$ and $Q_D=Q$. For $D=S^c$,
we take the complementary projections $1-A(t)$ and $1-Q$.
In either case $\|A_D(t)-Q_D\|\le\rho$ on $G$. Since the
shifts fix $\one$, the vector $f=\one\otimes P\delta_0$
satisfies
\[
 A_D(t)f=\one_D(t)f,\qquad \|f\|^2=|I'|>0 .
\]
Fix $x\in G\cap D$. We have $A_D(x)f=f$ but
$A_D(x+h)f=0$ whenever $x+h\in D^c$. To use the lower
bound for $A_D(x+h)$ on $\ran Q_D$, we first solve
$A_D(x)v_x=f$ in $\ran Q_D$. By Section~\ref{gapsection},
the solution is unique and $c\|v_x\|^2\le\|f\|^2$.

\ms
We use the part of $v_x$ corresponding to $x-\theta\in D^c$. For a Borel set $H\subset D^c$, let
\[
 \lambda_x(H)=\frac{\|(E(x-H)\otimes P)v_x\|^2}{\|v_x\|^2}
\]
and extend $\lambda_x$ by zero on $D$. Since
$E(x-D^c)\otimes P\le1-A_D(x)$, we have
$\lambda_x(\T^d)\le1-\|f\|^2/\|v_x\|^2\le1-c$.
Now let $x+h\in G\cap D^c$. On $\ran(1\otimes P)$ the
symbol of $A_D(t)$ is $\one_D(t-\theta)$ and on the
orthogonal complement $A_D(t)$ is independent of $t$.
Thus
\[
 A_D(x+h)(1-A_D(x))
   =E\big(x-(D^c\cap(D-h))\big)\otimes P .
\]
Since $A_D(x+h)f=0$ and $v_x\in\ran Q_D$, it follows that
\[
 \|v_x\|^2\lambda_x(D-h)
 =\|A_D(x+h)(v_x-f)\|^2
 =\|A_D(x+h)v_x\|^2\ge c\|v_x\|^2 .
\]
Since both $S$ and $S^c$ have positive measure,
\eqref{transferbound} implies in particular that $c\le1-c$.

\ms
Finally, if $x\in\overline{G\cap D^c}$, we choose $h_j\to0$
with $x+h_j\in G\cap D^c$. For each $y\in D^c\setminus\partial D$,
we have $\one_D(y+h_j)\to0$. Thus by dominated convergence,
\[
 c\le\lambda_x(D-h_j)
 \le\lambda_x(D^c\cap\partial D)
 +\int_{D^c\setminus\partial D}\one_D(y+h_j)\,d\lambda_x(y)
 \longrightarrow\lambda_x(D^c\cap\partial D). \qedhere
\]
\end{proof}

\begin{corollary}\label{compact}
If $B$ is compact and $L^2(I\times B)$ admits a Riesz basis
of exponentials, then $|\partial B|=0$. In particular, if $B$
is compact, nowhere dense and of positive measure, then
$L^2(I\times B)$ admits no Riesz basis of exponentials.
\end{corollary}

\begin{proof}
Let $S$ be the rescaled compact set. Every neighborhood of
$x\in\partial S$ contains an open ball in $S^c$, so
$x\in\overline{G\cap S^c}$. Since $S^c\cap\partial S=\varnothing$,
Proposition~\ref{transfer} with $D=S$ implies $x\notin G$.
Thus $|\partial S|=0$. Rescaling back yields $|\partial B|=0$.
\end{proof}

\ms
Removing a countable dense subset of an interval leaves
$L^2$ unchanged but makes the whole interval part of the
boundary. We therefore turn to the essential boundary
$Z=Z_S$. To arrange that $\partial S=Z$, we fix a countable
base of open balls. We add to $S$ the balls of the base on
which $S$ has full measure and remove those on which $S$
has measure zero. We change $S$ only on a null set and
every point outside $Z$ is now interior to $S$ or to $S^c$.

\begin{proposition}\label{essential}
For $D=S$ and $D=S^c$, we have
\begin{equation}\label{eb}
          c^2 |D\cap Z|\le (1-c)^2 |D^c\cap Z|.
\end{equation}
In particular, if $|Z|>0$, then both $S\cap Z$ and $S^c\cap Z$
have positive measure.
\end{proposition}

\begin{proof}
Let $B_0=D\cap Z$ and $B_1=D^c\cap Z$. Applying
Proposition~\ref{transfer} to the new representative of $S$,
we obtain $\lambda_x(B_1)\ge c$ for $x\in G\cap B_0$,
since $Z\subset\overline{G\cap D^c}$. To integrate this
bound, we shall recover the component of $v_x$ on $B_1$
from a single operator.

\ms
For $D=S$, let $\mathcal P_D,\mathcal Q_D$ be the projections
$\mathcal P,\mathcal Q$ in the proof of Lemma~\ref{sectionestimate}
for $K=S\times I'$. For $D=S^c$, we take their complements.
Let $R_j$ act as $P_{B_j\times I'}$ in each copy of
$\ell^2(\Z^{d+1})$ for $j=0,1$. Since $R_0\le\mathcal P_D$
and $\|\mathcal P_D-\mathcal Q_D\|\le\rho$, we can solve
$\mathcal P_Du=R_0g$ uniquely in $\ran\mathcal Q_D$ for
every $g$. We let $Vg=R_1u$. Interchanging the projections
in \eqref{pinv}, we obtain
\[
 V=R_1(\mathcal P_D|_{\ran\mathcal Q_D})^{-1}R_0
  =R_1(\mathcal Q_D\mathcal P_D\mathcal Q_D+1-\mathcal Q_D)^{-1}
       \mathcal Q_D R_0 .
\]
Since $R_1\le1-\mathcal P_D$ and $c\|u\|^2\le\|R_0g\|^2$,
\[
 \|Vg\|^2=\|R_1u\|^2\le\|u\|^2-\|R_0g\|^2
 \le\frac{1-c}{c}\|R_0g\|^2 .
\]

\ms
Let $e(\omega)=\delta_0$. To bound $\|Ve\|^2$ in terms of
$|B_1|$, we use Lemma~\ref{traceresult} with $r=0$. Then
$\mathcal D$ is the full multiplication algebra on $L^2(X,\mu)$,
so the fibers are one-dimensional and $\tau(T)=\langle Te,e\rangle$.
The projections $\mathcal P_D,\mathcal Q_D,R_0,R_1$ act
fiberwise over $X$ and are covariant in all lattice
coordinates. Thus they belong to $\calM$ for $r=0$ and
so does $V$ by the formula above. Since $V=R_1V$,
\[
 \|Ve\|^2=\tau(V^*V)=\tau(VV^*)=\|V^*R_1e\|^2
 \le\frac{1-c}{c}\|R_1e\|^2
 =\frac{1-c}{c}|B_1|\,|I'| .
\]

\ms
For the lower bound we return to \eqref{fiber} with $r=d$.
Under the unitary $\mathcal F_l W$ in Lemma~\ref{sectionestimate},
$e$ becomes the constant field $\one\otimes\delta_0$.
On the fiber at $x$ the projections $\mathcal P_D,\mathcal Q_D$
act as $A_D(x),Q_D$, respectively. Since $E(\{0\})\one=\one$,
we have
\[
 R_j(x)=E(x-B_j)\otimes P,\qquad
 R_0(x)(\one\otimes\delta_0)=\one_{B_0}(x)f .
\]
For $g=e$ the equation on the fiber is
$A_D(x)u(x)=\one_{B_0}(x)f$ in $\ran Q_D$. By uniqueness,
$u(x)=v_x$ on $B_0$ and $u(x)=0$ elsewhere, up to a null set.
For almost every $x\in B_0$, the definition of $\lambda_x$
in Proposition~\ref{transfer} yields
\[
 \|R_1(x)v_x\|^2=\lambda_x(B_1)\|v_x\|^2
 \ge c\|v_x\|^2
 \ge c\big(|I'|+\|R_1(x)v_x\|^2\big).
\]
The last inequality follows from $R_1(x)\le1-A_D(x)$ and
$\|A_D(x)v_x\|^2=|I'|$. Integration over $G\cap B_0$ yields
\[
 \frac{c}{1-c}|B_0|\,|I'|
 \le \int_{G\cap B_0}\|R_1(x)v_x\|^2\,dx
 =\|Ve\|^2\le\frac{1-c}{c}|B_1|\,|I'| .
\]
Cancelling $|I'|$ proves \eqref{eb}. Since rescaling back to
$B$ multiplies both sides by the same factor, the two choices
of $D$ yield the estimate in the introduction with
$C_0=((1-c)/c)^2$.
\end{proof}

\ms
Suppose now that $B$ is a bounded union of intervals whose
endpoints have only finitely many accumulation points.
Then $Z_B$ is countable and both sides of \eqref{eb} vanish.
Yet Lee~\cite{Lee} proved that if $t_0>t_1>\cdots>0$ and
$t_j\to0$, then $\bigcup_{j\ge0}[t_{2j+1},t_{2j})$ admits no
Riesz basis of exponentials. With several accumulation points,
the oscillations near one point may cancel those near another.
We shall see that a Riesz basis on the cylinder forces this
cancellation on each side separately. Away from the finite
set of accumulation points, each point has a neighborhood
containing no endpoints other than possibly the point itself.
On either side of the point in this neighborhood, each
interval contains the whole side or misses it. Thus the
indicator of the union has both one-sided limits there.

\begin{theorem}\label{finite}
Let $B\subset\R$ be bounded and measurable with $|B|>0$.
Suppose that $\one_B$ has a compactly supported Borel
representative $b$ with values in $\{0,1\}$ and that $b$ has
both one-sided limits at every point outside a finite set
$C\subset\R$. If $L^2(I\times B)$ admits a Riesz basis of
exponentials, then there are $\eta>0$ and integers $k_+,k_-$
for which
\begin{equation}\label{sum}
       \sum_{x\in C} b(x\pm t)=k_\pm
       \qquad\text{for a.e. }0<t<\eta .
\end{equation}
If $C\subset x_0+h\Z$ for some $x_0\in\R$ and $h>0$, then
\eqref{sum} is also sufficient for $L^2(B)$ to admit a Riesz
basis of exponentials. In particular, if $\#C\le2$, the
existence of a Riesz basis of exponentials on $I\times B$
implies its existence on $B$.
\end{theorem}

\begin{proof}
We first prove necessity. We rescale $B\times I$ as in
Section~\ref{gapsection} so that $\supp b$ and $C$ lie in
$(-1/2,1/2)$ after rescaling. Thus distinct points of $C$
remain distinct modulo one. We keep the notation $b,C$ and
extend $b$ periodically. In \eqref{fiber} we now have
$A(t)=\int_\T b(t-\theta)\,dE(\theta)\otimes P_{I'}$.
Fix $\sigma\in\{1,-1\}$. Since $C$ is finite, for almost
every $t>0$ the estimate \eqref{fiber} holds at $y+\sigma t$
for every $y\in C$.

\ms
Suppose that $\sum_{x\in C}b(x+\sigma t)$ is not almost
everywhere constant on any interval $(0,\eta)$. For each
$j\ge1$, we can choose $t_j,s_j\in(0,1/j)$ outside the
exceptional null set so that the two sums differ. Since
$\{0,1\}^C$ is finite, we may pass to a common subsequence
on which
\[
 b(x+\sigma t_j)=u_x,\qquad b(x+\sigma s_j)=v_x
 \quad(x\in C),\qquad
 \sum_{x\in C}u_x\ne\sum_{x\in C}v_x .
\]
Fix $y\in C$. If $y-\theta\notin C$ modulo one, then
$b(y+\sigma t_j-\theta)$ and $b(y+\sigma s_j-\theta)$ have
the same limit by the one-sided limit assumption. At
$\theta=y-x$ with $x\in C$, their limits are $u_x$ and $v_x$.
By dominated convergence the strong limits $A_u,A_v$ of
$A(y+\sigma t_j),A(y+\sigma s_j)$ are commuting projections
at distance at most $\rho$ from $Q$. Their difference is
\[
 A_u-A_v=\sum_{x\in C}(u_x-v_x)E(\{y-x\})\otimes P_{I'} .
\]
By \eqref{atom}, the positive and negative parts of this
difference have finite trace. They are precisely the two
projections left after removing $A_uA_v$, so their traces
are equal by Lemma~\ref{compare}. Hence
\[
 0=\tau(A_u-A_v)=|I'|\sum_{x\in C}(u_x-v_x)\one_\Gamma(y-x).
\]
By Lemma~\ref{traceresult}, $\Gamma$ is a subgroup.
Summing over one $y\in C$ from each coset represented in
$C$, we count each $x$ once. Hence $\sum u_x=\sum v_x$,
a contradiction. Undoing the rescaling and taking the
smaller of the two values of $\eta$ proves \eqref{sum}.

\ms
For sufficiency we return to the original coordinates and
fold $B$ with period $h$. To bring all points of $C$ to the
same endpoint, we choose $a\in x_0+h\Z$ and an integer $N>0$
with $B\cup\supp b\cup C\subset(a,a+Nh)$. For $0<t<h$,
the multiplicities at $t$ and $h-t$ are
\[
 M(t)=\sum_{k=0}^{N-1}b(a+kh+t),\qquad
 M(h-t)=\sum_{k=1}^{N}b(a+kh-t).
\]
At any interior point $t$, all the arguments $a+kh+t$ lie
outside $C$. Since $b$ takes only two values and has both
one-sided limits there, $M$ is constant on each side of $t$
in a small neighborhood. Near the endpoints, each $x\in C$
occurs once among the points $a+kh$ in each sum. By \eqref{sum},
the corresponding terms add up to $k_+$ and $k_-$, respectively,
for almost every small $t>0$. The other terms are constant
for small $t>0$. We cover $[0,h]$ by finitely many of these
neighborhoods and cut at their centers and endpoints. On
each remaining interval $M$ is constant almost everywhere.

\ms
To apply the folding lemma of Kozma and Nitzan~\cite{KN},
we rescale $B$ to $\widetilde B=(B-a)/(Nh)\subset[0,1)$.
For $1\le j\le N$, we have up to null sets
\[
 S_j=\left\{t\in[0,1/N):
       \sum_{k=0}^{N-1}\one_{\widetilde B}(t+k/N)\ge j\right\}
     =\{t\in[0,1/N):M(Nht)\ge j\}.
\]
Thus each $NS_j$ is a finite union of intervals up to a null
set. By Kozma and Nitzan~\cite{KN}, if $|S_j|>0$, we can
choose a Riesz basis on $NS_j$ with indices in $\Z$.
Rescaling, we obtain a Riesz basis $\E(\Lambda_j)$ on $S_j$
with $\Lambda_j\subset N\Z$. For a null set $S_j$, we take
$\Lambda_j=\varnothing$. By the folding lemma,
$\bigcup_{j=1}^N(\Lambda_j+j)$ indexes a Riesz basis on
$\widetilde B$. The inverse change of variables yields a
Riesz basis on $B$.
If $C$ consists of two points, we take $h$ to be their distance.
If $\#C\le1$, any $h>0$ works with a suitable $x_0$.
\end{proof}

\begin{figure}[!htbp]
\centering
\includegraphics[trim=1.2pt 1.2pt 1.2pt 1.2pt,width=378.073pt,height=90.86058pt]{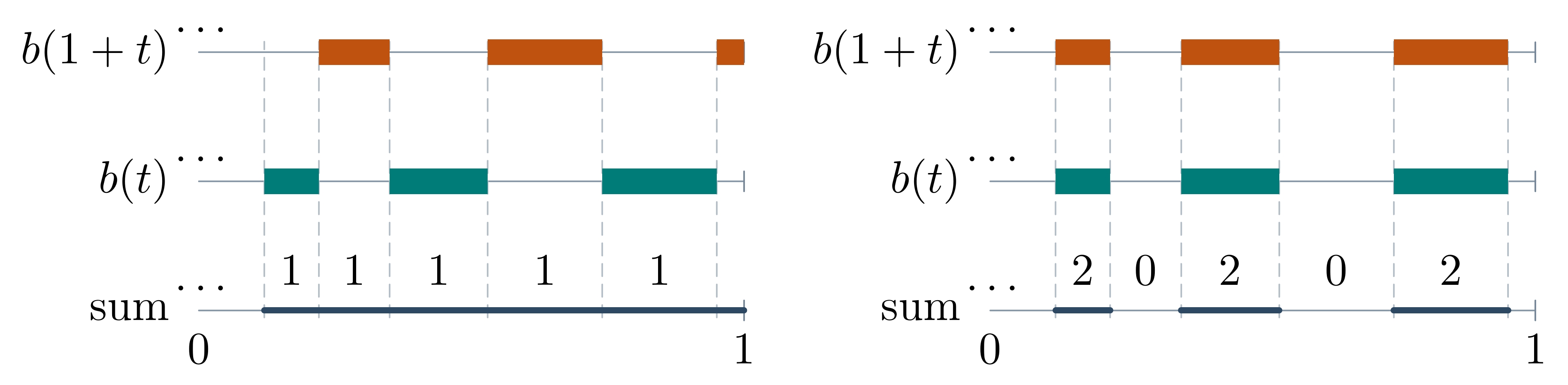}
\caption{Folding onto $[0,1)$. The sum is constant for
complementary pieces (left) and alternates between zero
and two for identical pieces (right).}
\label{foldingpic}
\end{figure}

\ms
To illustrate the case $C=\{0,1\}$, let
$A=\bigcup_{j\ge0}[t_{2j+1},t_{2j})$ as above, with $t_0<1$.
Figure~\ref{foldingpic} compares a variant of an example of
Lee~\cite{Lee} (left) with two copies of $A$ (right).
In both cases $\one_B(-t)+\one_B(1-t)=0$ for $0<t<1-t_0$.
For $0<t<1$, we have
\[
 \one_B(t)+\one_B(1+t)=
 \begin{cases}
   1 & \text{if } B=A\cup(1+([0,1)\setminus A)),\\
   2\one_A(t) & \text{if } B=A\cup(1+A).
 \end{cases}
\]
The first set tiles by $\Z$. In the second case the sum
alternates between zero and two on intervals of positive
length arbitrarily close to zero. By Theorem~\ref{finite},
$I\times B$ then admits no Riesz basis of exponentials.

\section{Open question}\label{open}

In the proof of Theorem~\ref{finite} we used the assumption
$C\subset x_0+h\Z$ only to pass from \eqref{sum} to a
Riesz basis on $B$. Folding with period $h$ then brings
all the exceptional points together, as in
Figure~\ref{foldingpic}. For $C=\{0,1,\sqrt2\}$ no choice
of $h>0$ has this property. The folding argument requires
a separate identity for each residue class modulo $h$,
whereas \eqref{sum} concerns only the sum over all of $C$.

\ms
Let $I$ be a bounded interval of positive length and let
$B\subset\R^d$ be bounded and measurable with $|B|>0$.
Suppose that $\E(\Sigma)$ is a Riesz basis in $L^2(I\times B)$
with bounds $a,b$. \emph{Must $L^2(B)$ admit a Riesz basis
of exponentials?} The question remains open even for $d=1$.

\ms
To see what the basis on the cylinder implies for $B$,
we consider functions which are constant in the first
variable. By Christensen~\cite{Christensen}, the bounds
$a,b$ also hold for the adjoint of the synthesis operator.
For $F(t,x)=|I|^{-1/2}g(x)$ with $g\in L^2(B)$, we obtain
\[
 a\|g\|_{L^2(B)}^2
 \le \sum_{(\alpha,\beta)\in\Sigma}
 \frac{|\widehat{\one_I}(\alpha)|^2}{|I|}
 |\widehat{g\one_B}(\beta)|^2
 \le b\|g\|_{L^2(B)}^2 .
\]
For the product basis in the introduction only the terms
with $\alpha=0$ remain. In general, counting each distinct
$\beta$ once with weight one can destroy the upper bound.
For example, take $I=B=[0,1]$, choose pairwise distinct
$\xi_k\in(0,1/4)$ for $k\in\Z$, and put
\[
 \Sigma=\{(k+1/2,m+\xi_k):k,m\in\Z\}.
\]
For each fixed $k$ these exponentials form an orthonormal
basis of $e_{k+1/2}\otimes L^2([0,1])$. The orthogonal direct
sum of these subspaces is $L^2([0,1]^2)$, so $\E(\Sigma)$ is
an orthonormal basis. Each $\beta=m+\xi_k$ occurs just once,
with weight $1/(\pi^2(k+1/2)^2)$. For $g=1$ on $B$, even
the terms with $m=0$ give a divergent unweighted sum, since
$|\widehat{\one_B}(\xi_k)|=\sin(\pi\xi_k)/(\pi\xi_k)\ge2/\pi$.

\ms
Since we are interested only in the existence of a basis
on $B$, we may choose a new countable set $\Lambda\subset\R^d$.
We call $\E(\Lambda)$ a \emph{frame} in $L^2(B)$ if the
unweighted sum
$\sum_{\lambda\in\Lambda}|\widehat{g\one_B}(\lambda)|^2$
is comparable to $\|g\|_{L^2(B)}^2$ uniformly in $g\in L^2(B)$.
A frame is complete but may be redundant. A \emph{Riesz
sequence} satisfies \eqref{synth} with $K=B$ but need not
be complete. It is natural, then, to look for a frame of
minimal density or a Riesz sequence of maximal density. For a separated set $\Lambda$,
Landau~\cite{Landau} proved the following bounds on the
Beurling densities, where $C_R=[-R,R]^d$.
\[
 \begin{aligned}
 D^-(\Lambda)&=\liminf_{R\to\infty}\inf_{x\in\R^d}
 \frac{\#(\Lambda\cap(x+C_R))}{|C_R|}\ge |B|
 &&\text{for a frame},\\
 D^+(\Lambda)&=\limsup_{R\to\infty}\sup_{x\in\R^d}
 \frac{\#(\Lambda\cap(x+C_R))}{|C_R|}\le |B|
 &&\text{for a Riesz sequence}.
 \end{aligned}
\]
A Riesz basis is both a frame and a Riesz sequence, so
its density must be $|B|$. By Enstad and van Velthoven~\cite{EV},
equality in either bound already implies that $L^2(B)$
admits a Riesz basis of exponentials, possibly with
different indices.

\ms
For any $B$ and $0<\epsilon<1$, Bownik and van Velthoven~\cite{BVF,BVR}
obtained a frame with $D^+\le(1+\epsilon)|B|$ and a Riesz
sequence with $D^-\ge(1-\epsilon)|B|$. The lower bounds may
tend to zero as $\epsilon\to0$. In \eqref{synth}, for instance,
the sum could then have arbitrarily small norm even when
$\sum_\lambda|c_\lambda|^2=1$.

\ms
Even with a uniform lower bound, a local limit may have density
zero. For $B=[0,1]$, let $\Lambda_j=\Z\setminus[-j,j]$,
$j=1,2,\ldots$. Each $\E(\Lambda_j)$ is orthonormal with lower Riesz
bound $1$. Since $\Z\setminus\Lambda_j$ is finite,
$D^-(\Lambda_j)=D^+(\Lambda_j)=1$. Yet $[-j,j]$ eventually
contains every fixed bounded interval. Thus $\Lambda_j$
converges locally to $\varnothing$ while
$\Lambda_j+2j=\Z\setminus[j,3j]$ converges locally to $\Z$.
Can we use the basis on $I\times B$ to choose the frames or
Riesz sequences above with a lower bound independent of $\epsilon$?

\ms
\begin{samepage}
\noindent\textbf{Authors' statement.} The authors take responsibility
for the content of this paper.

\ms
\noindent\textbf{Funding Declaration.} This work was supported by the NNSF
of China (Nos. 12661016, 12301104), the Jiangxi Provincial NSF (Nos.~20252BAC240186, 20242BAB26003), the Doctoral Scientific Research Foundation of Gannan Normal University (No. BSJJ202241).

\ms
\noindent\textbf{Conflict of interest.} The authors declare that
they have no conflict of interest.
\end{samepage}

\raggedbottom

\end{document}